\documentclass[reqno]{amsart}

\usepackage[utf8]{inputenc}
\usepackage[english]{babel}
\usepackage{amsmath,amsthm, amssymb}
\usepackage{lmodern}
\usepackage[dvipsnames]{pstricks}
\usepackage{enumitem} 
\usepackage{chngcntr}
\usepackage{dsfont}
\usepackage{geometry}
\usepackage{color}
\usepackage{mathtools}
\usepackage{graphicx}
\usepackage{esint}
\usepackage[titletoc,toc,title]{appendix}
\usepackage{mathrsfs}
\usepackage[pdfusetitle=true,bookmarksdepth=3]{hyperref}
\usepackage{amsrefs}
\usepackage{amsfonts}
\usepackage{accents}

\usepackage{orcidlink}
\usepackage{comment}
\usepackage{indentfirst,csquotes}

\newcommand\mathsubj[1]{
    \begingroup
   \let\and\\
    \par
    \noindent\textit{2020 Mathematics Subject Classification:} #1\par
    \endgroup
}

\DeclarePairedDelimiterX\set[1]\{\}{%

#1
}

\newtheorem{theorem}{Theorem}[section]
\newtheorem{lemma}[theorem]{Lemma}
\newtheorem{prop}[theorem]{Proposition}

\theoremstyle{definition}
\newtheorem{defn}[theorem]{Definition}
\newtheorem{cor}[theorem]{Corollary}
\newtheorem{rem}[theorem]{Remark}

\DeclareMathOperator*\diam{diam}

\DeclareMathOperator*\loc{loc}

\DeclareMathOperator*\tr{tr}

\newcommand*\diff{\mathop{} d}

\numberwithin{equation}{section}
\numberwithin{figure}{section}

    \author[Bohdan Bulanyi, Eleonora Cinti and Enzo Maria Merlino]{Bohdan Bulanyi $^{\orcidlink{0009-0006-4644-360X}}$,  Eleonora Cinti$^{\orcidlink{0000-0001-8266-8204}}$ and Enzo Maria Merlino$^{\orcidlink{0000-0001-8501-9613}}$}
	\date{\today}

    \address{Bohdan Bulanyi \orcidlink{0009-0006-4644-360X}: Universit\'e catholique de Louvain, Institut de Recherche en Math\'ematique et Physique, Chemin du Cyclotron 2 bte L7.01.01, 1348 Louvain-la-Neuve, Belgium}
	\email{bohdan.bulanyi@uclouvain.be}
    
	\address{Eleonora Cinti \orcidlink{0000-0001-8266-8204}: Dipartimento di Matematica, Universit\`a di Bologna, Piazza di Porta \\ S.Donato 5, 40126, Bologna-Italy}
	\email{eleonora.cinti5@unibo.it}
    
    \address{Enzo Maria Merlino \orcidlink{0000-0001-8501-9613}: Dipartimento di Matematica, Universit\`a di Bologna, Piazza di Porta \\ S.Donato 5, 40126, Bologna-Italy} %Department of Industrial Engineering (DIN), University of Bologna, Via Montaspro 97, Forlì (FC), 47121, Italy]
	\email{enzomaria.merlino2@unibo.it}

\date{\today}

\begin{document}

	\title{Regularity results for some anisotropic isoperimetric problems with double density}
	
	\begin{abstract}
We study the regularity properties of solutions to weighted anisotropic isoperimetric problems. More precisely, we establish a regularity result under the following weak assumptions on the densities: the $\alpha$-H\"older continuity of the perimeter density with respect to the spatial variables and mere continuity of the volume density. As a consequence, when the volume density is also H\"older continuous, we obtain the optimal regularity $C^{1,\frac{\alpha}{2-\alpha}}$, thereby extending a recent result for the isotropic setting to the anisotropic one.
 	\end{abstract}
	\maketitle
\tableofcontents

\section{Introduction}
Given $N \geq 2$, a measurable set $E\subset \mathbb{R}^{N}$ and two lower semicontinuous locally summable functions $f: \mathbb{R}^{N}\to (0, +\infty)$ and $h: \mathbb{R}^{N}\times \mathbb{S}^{N-1} \to (0,+\infty)$, we define the volume $V_{f}(E)$ of $E$ by
\[
V_{f}(E)=\int_{E}f(x)\diff x
\]
and the perimeter $P_{h}(E)$ of $E$ by
\begin{equation}\label{P_h}
P_{h}(E)=\int_{\partial ^{*} E}h(x, \nu(x)) \diff \mathcal{H}^{N-1}(x),
\end{equation}
whenever $E$ is of locally finite perimeter, where $\partial^{*} E$ is the reduced boundary of $E$ and $\nu(x)$ is the measure-theoretic outer unit normal at $x \in \partial^{*}E$, while we define $P_{h}(E)=+\infty$ otherwise. Let $m>0$ and $E$ be a minimizer of
\begin{equation}\label{min}
\inf\{P_{h}(F): F\subset \mathbb{R}^{N}\,\ \text{such that}\,\ V_{f}(F)=m\}.
\end{equation}
In \cite{PratelliSaracco_2020}*{Theorem C}, it was proved that if $f$ is locally bounded and $h=h(x)$ depends only on the spatial variable and is locally $\alpha$-H\"{o}lder continuous for some $\alpha \in (0,1]$, then $\partial E =\partial ^{*} E$ up to $\mathcal{H}^{N-1}$-negligible sets and $\partial ^{*}E$ is locally of class $C^{1, \sigma}$, with $\sigma=\frac{\alpha}{2N(1-\alpha)+2\alpha}$.

As it has been shown in \cite{BCS_2023}, the H\"older exponent $\sigma$ is not optimal (at least for H\"older continuous $f$). Indeed, if $h \in C^{0,\alpha}(\mathbb{R}^{N}, (0,+\infty))$ for some $\alpha \in (0,1)$ and we further assume that the volume density $f$ is of class $C^{0,\gamma}(\mathbb{R}^{N}, (0,+\infty))$ for some $\gamma \in (0,1)$, then for any solution $E$ to the isoperimetric problem with double density, we have that $\partial^{*} E$ is of class $C^{1,\frac{\alpha}{2-\alpha}}$, and such regularity is optimal (see \cite{BCS_2023}*{Example 1.2}).

The proof of such a result proceeds in two steps: one establishes suitable decay estimates for the solution of a comparison problem (obtained by freezing the density on the perimeter but still considering a weighted volume constraint), and then one needs to transfer such decay estimates to the solutions of the original weighted problem. This procedure allows one to strengthen the initial regularity $C^{1,\sigma}$ to $C^{1,\min\{\frac{\alpha}{2-\alpha}, \sigma+\frac{\gamma}{2}\}}$, where $\gamma$ is the H\"older exponent of $f$. Thus, replacing the initial exponent $\sigma$ with the improved $\sigma+\gamma/2$, one obtains $C^{1, \sigma+\frac{\gamma}{2}}$ regularity for $\partial^{*} E$. After a finite number of iterations, the authors in \cite{BCS_2023} obtain the optimal $C^{1,\frac{\alpha}{2-\alpha}}$ regularity for $\partial^{*} E$.

The aim of this paper is twofold. On the one hand, we generalize the results contained in \cite{PratelliSaracco_2020} and \cite{BCS_2023} to the anisotropic setting. In particular, we consider two different notions of weighted anisotropic perimeter. First, we consider the case in which the function $h$ in \eqref{P_h} is of the form $h(x, \nu)= g(x)\Phi(\nu)$, where $g$ is $\alpha$-H\"older continuous and $\Phi$ is a uniformly elliptic integrand (see Definition~\ref{def of uniformly elliptic integrand}). Then, we study the case $h(x,\nu)=\langle A(x)\nu,\nu\rangle^{1/2}$, where $A(x)=(A_{ij}(x))_{i,j=1}^N$ is a uniformly elliptic and $\alpha$-H\"older continuous matrix-valued function (see Section~\ref{Section 2.2}). This last notion of perimeter was considered in \cites{Taylor76,Simmons}. We establish the following result.
\begin{theorem}\label{thm optimal}

Let $\alpha, \gamma \in (0,1)$ and $f \in C^{0,\gamma}(\mathbb R^N; (0, +\infty))$.
Let $E$ be a minimizer for the minimization problem \eqref{min}, where $h:\mathbb{R}^{N}\times \mathbb{S}^{N-1}\to (0,+\infty)$ satisfies either \ref{case product} or \ref{case matrix} below:
\begin{enumerate}[label=(\roman*)]
\item \label{case product}   $h(x,\nu)= g(x)\Phi(\nu)$, where $g \in C^{0,\alpha}(\mathbb{R}^{N};(0,+\infty))$ and $\Phi$ is a uniformly elliptic integrand (see Definition~\ref{def of uniformly elliptic integrand});
\item \label{case matrix}  $h(x,\nu)=\langle A(x)\nu,\nu\rangle^{1/2}$, where $A(x)=(A_{ij}(x))_{i,j=1}^N$ is a uniformly elliptic and $\alpha$-H\"older continuous matrix-valued function (see Section~\ref{Section 2.2}).
\end{enumerate}

Then $\partial ^{*}E$ is locally of  class $C^{1, \frac{\alpha}{2-\alpha}}$.
\end{theorem}

As already mentioned before, by \cite{BCS_2023}*{Example 1.2}, such result is optimal.

Following the approach for the isotropic setting studied in \cites{BCS_2023,PratelliSaracco_2020}, in order to prove Theorem \ref{thm optimal}, we start by proving an initial $C^{1,\sigma}$ regularity result.
\begin{prop}\label{initial}
Let $h:\mathbb{R}^{N}\times \mathbb{S}^{N-1}\to (0,+\infty)$ and $f:\mathbb R^N\to(0,+\infty)$ be lower semicontinuous and locally bounded.  Let $\alpha \in (0,1)$ and $E$ be a minimizer for the minimization problem \eqref{min}.
We have:

\begin{enumerate}[label=(\roman*)]
\item  If $h(x,\nu)= g(x)\Phi(\nu)$, where $g \in C^{0,\alpha}(\mathbb{R}^{N};(0,+\infty))$ and $\Phi$ is a uniformly elliptic integrand (see Definition~\ref{def of uniformly elliptic integrand}), then $\partial^*E$ is locally of  class  $C^{1,\sigma}$, with $\sigma=\frac{\alpha}{2N(1-\alpha)+2\alpha}$;
\item if  $h(x,\nu)=\langle A(x)\nu,\nu\rangle^{1/2}$, where $A(x)=(A_{ij}(x))_{i,j=1}^N$ is a uniformly elliptic and $\alpha$-H\"older continuous matrix-valued function (see Section~\ref{Section 2.2}), then $\partial^*E$ is locally of  class $C^{1,\sigma}$, with $\sigma=\frac{\alpha}{4N(1-\alpha)+4\alpha}$.
\end{enumerate}
\end{prop}

The proof of this initial regularity consists in showing that if $E$ is an isoperimetric set for the weighted anisotropic problem (for the two choices of $h$ described above), then it is an almost minimal set for, respectively, two different notions of anisotropic perimeter. This fact follows by applying the so-called $\varepsilon-\varepsilon^\beta$ property of \cite{PratelliSaracco_2020}. Once we have the almost-minimality property of $E$, the initial regularity follows from the regularity results contained in \cites{Bombieri, Simmons}.

Starting from this initial regularity, we then improve it by introducing a suitable comparison problem and by using standard elliptic regularity, following the approach in \cite{BCS_2023}. Such an improvement step is carried out under weaker assumptions on $f$ than those considered in \cite{BCS_2023}. Indeed, a second aim of this work is to relax the assumption on the volume density. Observe that for the initial regularity of Proposition \ref{initial}, the H\"older continuity of $f$ is not needed and, at the same time, in Theorem \ref{thm optimal}, the optimal regularity $C^{1,\frac{\alpha}{2-\alpha}}$ holds for every $\gamma \in (0,1)$. Hence, the assumption that $f\in C^{0,\gamma}$ seems not to be necessary.

Here, we show that even considering merely continuous volume densities $f$, we are able to improve the initial regularity result by a certain modulus of continuity. In order to state our main result, let us give the following definition:
\begin{defn}\label{defn phi-regularity class}
Let  $r_{0}>0$ and $\varphi:(0,r_{0})\to (0, +\infty)$ be a nondecreasing function satisfying the Dini condition $\int_{0}^{r_{0}}\varphi(t)\frac{\diff t}{t}<+\infty$. We say that a function $u$ belongs to the class $C^{1, \varphi}$ if $u \in C^1$ and its gradient has a modulus of continuity $\vartheta(r)$ satisfying the inequality $$\vartheta(r)\leq C \int_{0}^{r}\varphi(t)\frac{\diff t}{t},$$ where $C>0$ depends on $Du$, for all sufficiently small $r > 0$.
\end{defn}

We can now state our main result.
\begin{theorem}\label{thm regularity}
 Let $f :\mathbb{R}^{N} \to (0,+\infty)$ be continuous and bounded.
Let $\alpha \in (0,1)$ and $E$ be a minimizer for the minimization problem \eqref{min}, where $h:\mathbb{R}^{N}\times \mathbb{S}^{N-1}\to (0,+\infty)$ satisfies either \ref{P case T1.4} or \ref{A case T1.4} below:
\begin{enumerate}[label=(\roman*)]
\item \label{P case T1.4}  $h(x,\nu)= g(x)\Phi(\nu)$, where $g \in C^{0,\alpha}(\mathbb{R}^{N};(0,+\infty))$ and $\Phi$ is a uniformly elliptic integrand (see Definition~\ref{def of uniformly elliptic integrand});
\item \label{A case T1.4}  $h(x,\nu)=\langle A(x)\nu,\nu\rangle^{1/2}$, where $A(x)=(A_{ij}(x))_{i,j=1}^N$ is a uniformly elliptic and $\alpha$-H\"older continuous matrix-valued function (see Section~\ref{Section 2.2}).
\end{enumerate}
Then $\partial ^{*}E$ is locally of class $C^{1, \varphi}$ (see Definition~\ref{defn phi-regularity class}), with $\varphi(t)=\max\{t^{\frac{\alpha}{2-\alpha}}; t^{\sigma}\omega^{s}(t)\}$, where $\omega$ is a modulus of continuity of $f$ on a compact set depending on a \emph{regular} point $x$ of $\partial^{*} E$,  $\sigma$ is the order found in Proposition~\ref{initial} for \ref{P case T1.4} and \ref{A case T1.4}, respectively, and $s \in (0, 1-\sigma)$ is arbitrary. Moreover, $s$ can be taken to be $1$ if there exist constants $\eta \in (0, 1-\sigma)$ and $C>0$ such that, for each sufficiently small $\varrho>0$ and each $r \in (0, \varrho]$, the following holds
\[
\omega(\varrho) \leq C\Bigl(\frac{\varrho}{r}\Bigr)^{\eta}\omega(r).
\]
\end{theorem}

{\begin{rem}
Notice that under the assumption that the isoperimetric set $E$ is bounded, the modulus of continuity $\omega$ in the statement of Theorem \ref{thm regularity} can be taken independent on $x\in \partial^*E$. For example, this is the case under the assumption $f \in L^\infty(\mathbb R^N)$ and $h\in L^\infty(\mathbb R^N\times \mathbb S^{N-1}$), by \cite[Theorem B]{PratelliSaracco_2020} (see also \cite[Theorem A]{CP_2017}).
    \end{rem}}
    
Our optimal result Theorem \ref{thm optimal} is a consequence of the above result. Indeed, if  $f\in C^{0,\gamma}$ for some $0<\gamma<1$, i.e., $\omega(t) = Ct^{\gamma}$, then the proof of Theorem~\ref{thm regularity} remains valid without the boundedness assumption on $f$ and yields an improvement of H\"older type. More precisely, it says that $\partial^{*}E$ is locally of class $C^{1,\varphi}$, with $\varphi(t)=\max\{t^{\frac{\alpha}{2-\alpha}}; t^{\sigma+\frac{\gamma}{2}}\}$ or $\varphi(t)=\max\{t^{\frac{\alpha}{2-\alpha}}; t^{\sigma+\gamma}\}$ if $\gamma<1-\sigma$, and hence we improve the initial regularity $C^{1,\sigma}$ at least to $C^{1,\min\{\frac{\alpha}{2-\alpha}; \sigma+\frac{\gamma}{2}\}}$. In this case, we can then apply the iterative procedure of \cite{BCS_2023} to recover the optimal regularity $C^{1,\frac{\alpha}{2-\alpha}}$.

Let us now describe briefly the ideas of the proof of Theorem \ref{thm regularity}.

Thanks to the initial regularity result, we can represent the reduced boundary of isoperimetric sets as the graph of a $C^{1,\sigma}$ function $u$ and study the corresponding minimization problem written in terms of $u$. In order to obtain optimal decay estimates for $u$, we introduce a suitable comparison problem by freezing the function $h$ defining the perimeter but keeping the original density $f$ for the volume constraint. In particular, we work with the Euler-Lagrange equation for the comparison problem, which makes it necessary to assume that $f$ is continuous on vertical lines $\{x^{\prime}\}\times \mathbb{R}$ for almost all $x^{\prime} \in \mathbb{R}^{N-1}$. Using this equation, we can derive decay estimates for the solution to the comparison problem, which we then transfer to the original solution $u$. In this procedure, suitable estimates for the Lagrange multiplier $\lambda$ (which comes from the volume constraint) play a crucial role.

We emphasize that in \cite{BCS_2023} the H\"older continuity of the volume density $f$ was essential in order to obtain such estimates on $\lambda$. Here, we use a versatile approach, which allows us to consider merely continuous density $f$ while still obtaining estimates on $\lambda$.  If $f \in C^{0,\gamma}$, the first estimate on $\lambda$ is established using the H\"older continuity of $f$. We then derive an $L^\infty$-estimate for the difference between $u$ and the solution to the comparison problem, using a Moser iteration (see Lemma~\ref{lemma boundedness}), which allows us to exploit the regularity estimates established when $f$ is continuous and bounded. Finally, once we have decay estimates for $u$ involving a certain modulus of continuity, the desired regularity result follows from the work \cite{ASNSP_1965} by Spanne, which generalizes the Campanato characterization of H\"older continuous functions to more general moduli of continuity.

The paper is organized as follows:
\begin{itemize}
    \item In Section~\ref{Section 2}, we establish the initial regularity result of Proposition \ref{initial}. Even if the proof follows the same line, for the sake of clarity we consider the two cases \[h(x,\nu)=g(x)\Phi(\nu) \quad \text{and} \quad h(x,\nu)=\langle A(x) \nu,\nu \rangle^{1/2}\] separately.
    \item Sections \ref{Section 3}, \ref{Section 4}, and \ref{Section 5} contain all the preparatory lemmas and the proof of Theorem \ref{thm regularity}.
    \item Finally, in Section~\ref{Section 6}, we prove Theorem \ref{thm optimal}.
\end{itemize}

\subsection*{Conventions and Notation} \textit{Conventions:} in this paper, Euclidean spaces are endowed with the Euclidean inner product $\langle a,b\rangle =a^{\mathrm{T}}b$ and the induced norm $|a|=\sqrt{a^{\mathrm{T}}a}$. By $N$ we denote an integer greater than or equal to 2. 

\noindent \textit{Notation}:  for $r>0$, $B_{r}(x')$, $\smash{\overline{B}_{r}}(x')$, and $\partial{B}_{r}(x')$ denote, respectively,  the open ball in $\mathbb{R}^{N-1}$, the closed ball in $\mathbb{R}^{N-1}$, and the $(N-2)$-sphere with center $x'$ and radius $r$.  If the center is at the origin, we write $B_{r}$, $\smash{\overline{B}_{r}}$ and $\partial B_{r}$ the corresponding balls and the $(N-2)$-sphere. We shall write points of $\mathbb{R}^{N}$ as $x=(x^{\prime}, t)$ with $x^{\prime} \in \mathbb{R}^{N-1}$ and $t\in \mathbb{R}$. The gradient of a function $u:\mathbb{R}^{N-1}\to \mathbb{R}$ (respectively, the Hessian) will be denoted by $Du$ (respectively, $D^{2}u$). For a function $\Phi:\mathbb{R}^{N}\to \mathbb{R}$, the Hessian of $\Phi$ will be denoted by $D^{2}_{x}\Phi$.  If $U\subset \mathbb{R}^{N-1}$ is Lebesgue measurable, then for $ p \in [1,+\infty)\cup \{+\infty\}$, $L^{p}(U)$ will denote the space consisting of all real measurable functions on $U$ that are $p^{\textup{th}}$-power integrable on $U$ if $p \in [1,+\infty)$ and are essentially bounded if $p=+\infty$. By $C^{\infty}_{c}(U)$ we denote the space of functions in $C^{\infty}(U)$ with compact support in $U$. 
Given a set of locally finite perimeter $E \subset \mathbb{R}^{N}$, a Borel set $G \subset \mathbb{R}^{N}$ and an anisotropy function  $\Phi: \mathbb R^N \rightarrow [0, + \infty)$, we shall denote by $P_{\text{Eucl}}(E; G)$ the Euclidean perimeter of $E$ in $G$ and by $P_\Phi(E; G)$ the anisotropic perimeter of $E$ in $G$, i.e:
$$P_{\text{Eucl}}(E; G) =\mathcal H^{N-1} (\partial^*E \cap G),\quad \quad P_\Phi(E; G):=\int_{G \cap \partial^{*}E}\Phi(\nu(x))\,d\mathcal H^{N-1}(x).$$ If $w \in L^{1}_{\loc}(\mathbb{R}^{N-1}; \mathbb{R}^{N-1})$, we denote its average on a bounded measurable set $U\subset \mathbb{R}^{N-1}$ by
\[
(w)_{U}:=\frac{1}{|U|}\int_{U}w \diff x^{\prime},
\]
where $|U|$ is the Lebesgue measure of $U$.

\section{Initial regularity results} \label{Section 2}
In this section, we provide the proof of Proposition~\ref{initial}. Although the underlying argument remains the same, we treat the two distinct anisotropies separately for expository clarity.

We recall the so-called $\varepsilon-\varepsilon^{\beta}$ property, introduced in \cites{CintiPratelli_2017,PratelliSaracco_2020}.
\begin{defn}\label{def of epsilon-epsilonbeta}
Let $E \subset \mathbb{R}^{N}$ be a set of locally finite perimeter and $\beta \in [0,1]$. We say that $E$ possesses the $\varepsilon-\varepsilon^{\beta}$ property (relative to the densities $f$ and $h$) if for each ball $B \subset \mathbb{R}^{N}$ such that $\mathcal{H}^{N-1}(B\cap \partial^{*}E)>0$, there exist constants $C>0$ and $\overline{\varepsilon}>0$ such that for each $\varepsilon \in (-\overline{\varepsilon}, \overline{\varepsilon})$, there exists a set $F \subset \mathbb{R}^{N}$ such that 
\[
F\Delta E \Subset B, \,\ \,\ \,\  V_{f}(F)-V_{f}(E)=\varepsilon, \,\ \,\  \,\ P_{h}(F)- P_{h}(E) \leq C|\varepsilon|^{\beta}.
\]
\end{defn}
It is also worth recalling the definition of locally quasi-minimal sets and the notion of \emph{porosity}.

\begin{defn}\label{def quasi minimal}
Let $E\subset \mathbb{R}^{N}$ be a set of locally finite perimeter. We say that $E$ is locally quasi-minimal if for each ball $B \subset \mathbb{R}^{N}$, there exists a constant $K>0$ such that for each ball $B_{r}(x)\subset B$, we have
\[
P_{\mathrm{Eucl}}(E; B_{r}(x)) \leq K r^{N-1}.
\]
\end{defn}

\begin{defn} We say that $E$ is \emph{porous} if there exists a constant $\delta>0$ such that for each $x \in \partial E$ and for each sufficiently small $r>0$ (possibly depending on $x$), there are two balls $B_{1}, B_{2} \subset B_{r}(x)$, both with radius $\delta r$, such that $B_{1} \subset E$ and $B_{2} \subset \mathbb{R}^{N}\setminus E$. 
\end{defn}

\subsection{Initial regularity result for the case \texorpdfstring{$h(x,\nu)=g(x) \Phi(\nu)$}{}}
We start with the following definition.

\begin{defn}\label{def of uniformly elliptic integrand}
Given $\Lambda\geq 1$, we say that a mapping $\Phi:\mathbb{R}^{N} \to [0, +\infty)$ is a uniformly elliptic integrand with ellipticity constant $\Lambda$ if the following assertions hold:
\begin{enumerate}[label=(\roman*)]
\item \label{assert 1} $\Phi(tx)=t\Phi(x)$ for each $x \in \mathbb{R}^{N}$ and each $t>0$.
\item \label{assert 2} $\Phi\in C^{2,1}(\mathbb{S}^{N-1})$.
\item  \label{assert 3} For any $\nu, \widetilde{\nu} \in \mathbb{S}^{N-1}$,
\[
\frac{1}{\Lambda}\leq \Phi(\nu) \leq \Lambda
\]
and 
\[
|D_{x}\Phi(\nu)|+|D^{2}_{x} \Phi(\nu)|+\frac{|D^{2}_{x}\Phi(\nu)- D^{2}_{x}\Phi(\widetilde{\nu})|}{|\nu-\widetilde{\nu}|} \leq \Lambda.
\]
\item \label{assert 4} For each $x \in \mathbb{R}^{N} \setminus \{0\}$ and each $\xi \in \mathbb{R}^{N}$,
\[
\langle D^{2}_{x}\Phi(x) \xi, \xi \rangle \geq \frac{1}{\Lambda|x|}\Bigl|\xi -\Bigl\langle \xi, \frac{x}{|x|}\Bigr\rangle \frac{x}{|x|}\Bigr|^{2}.
\]
\end{enumerate}
\end{defn}
We recall also the notion of locally $(\eta, \Phi)$-almost-minimal sets.
\begin{defn}\label{almost minimal Phi}
We say that a set $E\subset \mathbb{R}^{N}$ of locally finite perimeter is locally $(\eta, \Phi)$-almost-minimal for some $\eta \in (0,1]$ and some uniformly elliptic integrand $\Phi$ if for each ball $B\subset \mathbb{R}^{N}$,  there exists a constant $C>0$ such that for each ball $B_{r}(x)\subset B$ and for each set $F\subset \mathbb{R}^{N}$ of locally finite perimeter such that $F\Delta E \Subset B_{r}(x)$, we have
\[
P_{\Phi}(E; B_{r}(x)) \leq P_{\Phi}(F; B_{r}(x)) + Cr^{N-1+\eta}.
\]
\end{defn}

The following theorem is a consequence of the regularity results coming from \cites{DavidSemmes, Figalli_2017, GG_1984, KKLS, SSA, Tamanini_1982, Bombieri} (the reader may also consult \cites{DPhMaggi, DePhilMag}).

\begin{theorem}\label{theorem reganisotropicellippar}
Let $E\subset \mathbb{R}^{N}$ be a set of locally finite perimeter. If $E$ is locally quasi-minimal, then $E$ is porous and $\partial E=\partial^{*}E$ up to $\mathcal{H}^{N-1}$-negligible sets. Moreover, if $E$ is locally $(\eta, \Phi)$-almost-minimal for some $\eta \in (0,1]$ and some uniformly elliptic integrand $\Phi$, then $\partial E$ is $C^{1, \eta/2}$ outside a singular set of $\mathcal{H}^{N-3}$-measure zero.
\end{theorem}

We now prove the initial regularity result for isoperimetric sets when the perimeter density has the form $$h(x, \nu)=g(x)\Phi(\nu).$$ The idea of the proof is to show that any isoperimetric set $E$ is locally quasi-minimal and locally $(2\sigma, \Phi)$-almost-minimal. 
\begin{prop}[See Proposition \ref{initial} in the Introduction]\label{theorem initial regularity product}
Let $\alpha \in (0, 1]$ and $f:\mathbb{R}^{N}\to (0,+\infty)$ be lower semicontinuous and locally bounded. Let $h :\mathbb{R}^{N}\times \mathbb{S}^{N-1} \to (0,+\infty)$ be such that $h(x, \nu)=g(x)\Phi(\nu)$ for every $(x, \nu)\in \mathbb{R}^{N}\times \mathbb{S}^{N-1}$, where $g: \mathbb{R}^{N}\to (0,+\infty)$ is locally $\alpha$-H\"older continuous  and $\Phi$ is a uniformly elliptic integrand. Then the boundary of any isoperimetric set is $C^{1, \sigma}$ regular outside a singular set of $\mathcal{H}^{N-3}$-measure zero, where
\begin{equation}\label{eq regularityexponentsigma}
\sigma=\frac{\alpha}{2N(1-\alpha)+2\alpha}.
\end{equation}
\end{prop}
\begin{proof}
Let $E\subset \mathbb{R}^{N}$ be an isoperimetric set. By \cite{PratelliSaracco_2020}*{Theorem C}, $E$ is locally quasi-minimal. Thus, it suffices to prove that $E$ is locally $(2\sigma, \Phi)$-almost-minimal and apply Theorem~\ref{theorem reganisotropicellippar}. To this end, fix an arbitrary  ball $B \subset \mathbb{R}^{N}$. In view of the quasi-minimality of $E$, there exists a constant $K>0$ such that for each ball $B_{r}(x)\subset B$, we have
\begin{equation}\label{eq quasiminbrx1}
P_{\mathrm{Eucl}}(E; B_{r}(x)) \leq Kr^{N-1}.
\end{equation}
Since $f$ is locally bounded, $g:\mathbb{R}^{N}\to (0, +\infty)$ is locally $\alpha$-H\"older continuous and $\Phi$ is a uniformly elliptic integrand (see the assertion \ref{assert 3} in Definition~\ref{def of uniformly elliptic integrand}), there exists a constant $M>0$ such that for each $x \in B$ and for each $\nu \in \mathbb{S}^{N-1}$, 
\begin{equation}\label{eq boundsondenitiesfgphi}
\frac{1}{M}\leq f(x) \leq M, \,\ \,\ \,\ \frac{1}{M}\leq g(x) \leq M, \,\ \,\ \,\ \frac{1}{M}\leq \Phi(\nu) \leq M. 
\end{equation}
By \eqref{eq quasiminbrx1} and \eqref{eq boundsondenitiesfgphi},
\begin{equation}\label{eq phiquasiminbrx1}
P_{\Phi}(E; B_{r}(x)) \leq M P_{\mathrm{Eucl}}(E; B_{r}(x)) \leq  KM r^{N-1}.
\end{equation}
Fix two disjoint balls $B_{1}$ and $B_{2}$ such that $\mathcal{H}^{N-1}(B_{i}\cap \partial^{*}E)>0$ for each $i \in \{1,2\}$. Let $(C_{1}, \overline{\varepsilon}_{1})$ and $(C_{2}, \overline{\varepsilon}_{2})$ be the pairs of constants coming from Definition~\ref{def of epsilon-epsilonbeta} for $B_{1}$ and $B_{2}$, respectively. Define $C_{3}=\max\{C_{1}, C_{2}\}$, $\overline{\varepsilon}=\min\{\overline{\varepsilon}_{1}, \overline{\varepsilon}_{2}\}$ and
\begin{equation}\label{def of overliner}
\overline{r}=\min\Bigl\{\Bigl(\frac{\overline{\varepsilon}}{M\omega_{N}}\Bigr)^{\frac{1}{N}}, \,\ \frac{\mathrm{dist}(B_{1}, B_{2})}{2}\Bigr\}.
\end{equation}
Fix an arbitrary ball $B_{r}(x)\subset B$. If $r \geq \overline{r}$, then, using \eqref{eq boundsondenitiesfgphi}, we obtain
\begin{equation}\label{eq sigmaphimin1fst}
P_{\Phi}(E; B_{r}(x))\leq MP_{h}(E; B_{r}(x))\leq \frac{MP_{h}(E)}{\overline{r}^{N-1+2\sigma}}r^{N-1+2\sigma}.
\end{equation}
Assume that $r <  \overline{r}$. Then, in view of \eqref{def of overliner}, $B_{r}(x)$ cannot intersect both $B_{1}$ and $B_{2}$. Without loss of generality, we can assume that $B_{r}(x)\cap B_{1}=\emptyset$. Let $F \subset \mathbb{R}^{N}$ be a set of locally finite perimeter such that $F\Delta E \Subset B_{r}(x)$. Define 
\[
\varepsilon=V_{f}(E\cap B_{r}(x))-V_{f}(F\cap B_{r}(x)).
\] 
By \eqref{eq boundsondenitiesfgphi} and \eqref{def of overliner}, $|\varepsilon|<\overline{\varepsilon}$. By the $\varepsilon-\varepsilon^{\beta}$ property \cite{PratelliSaracco_2020}*{Thereom A}, where
\[
\beta=\frac{\alpha+(N-1)(1-\alpha)}{\alpha+N(1-\alpha)},
\]
there exists a set $H \subset \mathbb{R}^{N}$ such that $H\Delta E \Subset B_{1}$, $V_{f}(H)=V_{f}(E)+\varepsilon$ and 
\begin{equation}\label{eq esteebetaper90393990}
P_{h}(H)\leq P_{h}(E)+C_{3}|\varepsilon|^{\beta}.
\end{equation}
Defining $\widetilde{E}=(H\setminus B_{r}(x))\cup (F\cap B_{r}(x))$, we observe that $V_{f}(\widetilde{E})=V_{f}(E)$. Since $E$ is an isoperimetric set, $P_{h}(E)\leq P_{h}(\widetilde{E})$. This, together with \eqref{eq esteebetaper90393990}, yields 
\begin{equation*}
\begin{split}
P_{h}(E)&\leq P_{h}(H)+P_{h}(F; B_{r}(x))-P_{h}(E; B_{r}(x))\\
& \leq P_{h}(E)+C_{3}|\varepsilon|^{\beta}+P_{h}(F; B_{r}(x))-P_{h}(E; B_{r}(x))
\end{split}
\end{equation*}
and hence 
\begin{equation}\label{eq kmfoi34f30k03k4}
P_{h}(E; B_{r}(x)) \leq P_{h}(F; B_{r}(x)) + C_{3}(M\omega_{N}r^{N})^{\beta}.
\end{equation}
Define $\overline{m}:=\max\{g(y): x \in \smash{\overline{B}_{r}}(x)\}\geq \frac{1}{M}$ (see \eqref{eq boundsondenitiesfgphi}). Using this, the fact that $g$ is $\alpha$-H\"older continuous in $\smash{\overline{B}_{r}}(x)$ and \eqref{eq kmfoi34f30k03k4}, we have 
\begin{equation*}
\begin{split}
(\overline{m}-C_{4}r^{\alpha})P_{\Phi}(E; B_{r}(x))&\leq P_{h}(E; B_{r}(x)) \leq P_{h}(F; B_{r}(x)) + C_{3}(M \omega_{N}r^{N})^{\beta}\\
&\leq \overline{m} P_{\Phi}(F; B_{r}(x))+C_{3}(M \omega_{N}r^{N})^{\beta}.
\end{split}
\end{equation*}
This, together with \eqref{eq phiquasiminbrx1} and the fact that $\overline{m} \geq \frac{1}{M}$, implies that 
\begin{equation}\label{eq sigmaphimin2}
\begin{split}
P_{\Phi}(E; B_{r}(x)) &\leq P_{\Phi}(F; B_{r}(x))+C_{4}KM^{2}r^{N-1+\alpha}+C_{3}M^{1+\beta}\omega^{\beta}_{N}r^{N\beta}\\
& \leq  P_{\Phi}(F; B_{r}(x))+C_{5}r^{N\beta},
\end{split}
\end{equation}
where the last estimate comes, since  $N\beta \leq N-1+\alpha$. Combining \eqref{eq sigmaphimin1fst} and \eqref{eq sigmaphimin2} yields that $E$ is locally $(2\sigma, \Phi)$-almost-minimal, with $2\sigma=N\beta-(N-1)$. The proof then follows from Theorem~\ref{theorem reganisotropicellippar}. 
\end{proof}

\subsection{Initial regularity result for the case \texorpdfstring{$h(x,\nu)=\langle A(x)\nu,\nu\rangle^{1/2}$}{}}\label{Section 2.2}
We now consider minimizers of \eqref{min}
when
	\begin{align}\label{anisotropic surface energy}
		P_h(E)=\int_{\partial^\ast E} \langle A(x)\nu(x),\nu(x)\rangle^{1/2} \, d\mathcal H^{N-1}(x),
	\end{align}
	where $A=(A_{ij}(x))_{i,j=1}^N$ is a uniformly elliptic and H\"older continuous matrix-valued function, which means that $A$ is a measurable function on $\mathbb R^N$ that takes values in $\mathrm{Sym}(N)\subset \mathbb{R}^{N\times N}$ such that there exist  constants $\Lambda_A \in [1, +\infty)$ and $\alpha\in(0,1)$ such that for any $x, y, \xi \in \mathbb{R}^{N}$,
	\begin{align}\label{uniform-ell}
		\Lambda_A^{-1} |\xi|^2\leq \langle A(x)\xi,\xi\rangle \leq \Lambda_A |\xi|^2
	\end{align}
	 and 
	\begin{align}\label{Holder norm ineq}
		|A(x)-A(y)|\leq [A]_{C^{0,\alpha}(\mathbb{R}^{N})}|x-y|^\alpha,
	\end{align}
	where
	\begin{equation*}
    [A]_{C^{0,\alpha}(\mathbb{R}^{N})}:=\sup_{x\not= y} \frac{|A(x)-A(y)|}{|x-y|^\alpha}<+\infty. 
	\end{equation*}

When dealing with densities of the form $h(x,\nu)=\langle A(x)\nu,\nu\rangle^{1/2}$, where \(A\in C^{0,\alpha}(\mathbb R^N; \mathrm{Sym}(N))\) is uniformly elliptic, one cannot reduce the problem to the framework of locally \((\eta,\Phi)\)-almost-minimal sets. Moreover, the spatial dependence of the density \(h\) must also be taken into account. Relying on \cite[Theorem~1.1]{Simmons}, we can nevertheless adapt the argument to the present setting.

We recall the notion of locally $(\eta, A)$-almost-minimal sets.
\begin{defn}\label{def A-a-m}
Let $\eta \in (0,1)$, \(A\in C^{0,\eta}(\mathbb R^N; \mathrm{Sym}(N))\) be uniformly elliptic (see \eqref{uniform-ell}) and $P_{h}$ be as in \eqref{anisotropic surface energy}. We say that a set $E\subset \mathbb{R}^{N}$ of locally finite perimeter is locally $(\eta, A)$-almost-minimal if for each ball $B\subset \mathbb{R}^{N}$,  there exists a constant $C>0$ such that for each ball $B_{r}(x)\subset B$ and for each set $F\subset \mathbb{R}^{N}$ of locally finite perimeter such that $F\Delta E \Subset B_{r}(x)$, we have  
\begin{equation}\label{almostminimal-A}
        P_h(E;B_r(x))\leq P_h(F;B_r(x))+C r^{N-1+\eta}.
        \end{equation}
\end{defn}
\begin{theorem}[{\cite{Simmons}*{Theorem 1.1}}]\label{maintheoremSimm}
		Let $\eta\in (0,1)$ and $A \in C^{0,\eta}(\mathbb{R}^{N}; \mathrm{Sym}(N))$ be uniformly elliptic (see \eqref{uniform-ell}). If $E \subset \mathbb{R}^{N}$ is a locally $(\eta, A)$-almost-minimal set (see Definition~\ref{def A-a-m}), then $\partial E$ is a $C^{1,\eta/4}$ hypersurface outside a singular set of Hausdorff dimension at most $N-8$. Moreover, if $N=8$, then the singular set has no accumulation points in $\mathbb{R}^{N}$. 
	\end{theorem}

Now, in order to prove the initial regularity result in the present case, we follow the same idea of the proof of Proposition \ref{theorem initial regularity product}, showing that any isoperimetric set is locally quasi-minimal and satisfies \eqref{almostminimal-A}. 

\begin{prop}[See Proposition \ref{initial} in the Introduction] \label{theorem reganisotropicellippar-A}
Let $A:\mathbb{R}^N\to \mathrm{Sym}(N)$ satisfy \eqref{uniform-ell} and \eqref{Holder norm ineq} 
and $f:\mathbb{R}^{N}\to (0,+\infty)$ be lower semicontinuous and locally bounded. Let $E\subset \mathbb{R}^{N}$ be an isoperimetric set for $P_h$. Then $\partial E$ is $C^{1,{\sigma}}$ outside a singular set of Hausdorff dimension at most ${N-8}$, where 
\begin{equation}\label{sigma-for-A}
\sigma=\frac{\alpha}{4N(1-\alpha)+4\alpha}.
\end{equation}
Moreover, if $N=8$, then the singular set has no accumulation points in $\mathbb{R}^{N}$.
\end{prop}

\begin{proof}
By \cite{PratelliSaracco_2020}*{Theorem C}, $E$ is locally quasi-minimal. Let us prove that $E$ is locally $(4\sigma, A)$-almost-minimal (see \eqref{almostminimal-A}) to apply Theorem \ref{maintheoremSimm}. Arguing as before, let us fix an arbitrary  ball $B \subset \mathbb{R}^{N}$ and two disjoint balls $B_{1}$ and $B_{2}$ such that $\mathcal{H}^{N-1}(B_{i}\cap \partial^{*}E)>0$ for each $i \in \{1,2\}$. Let $(C_{1}, \overline{\varepsilon}_{1})$ and $(C_{2}, \overline{\varepsilon}_{2})$ be the pairs of constants coming from Definition~\ref{def of epsilon-epsilonbeta} for $B_{1}$ and $B_{2}$, respectively. Define $C_{3}=\max\{C_{1}, C_{2}\}$, $\overline{\varepsilon}=\min\{\overline{\varepsilon}_{1}, \overline{\varepsilon}_{2}\}$ and
\begin{equation}\label{def of overliner-A}
\overline{r}=\min\Bigl\{\Bigl(\frac{\overline{\varepsilon}}{M\omega_{N}}\Bigr)^{\frac{1}{N}}, \,\ \frac{\mathrm{dist}(B_{1}, B_{2})}{2}\Bigr\},
\end{equation}
where the constant $M>0$ is such that $\frac{1}{M}\leq f(y) \leq M$ for any $y\in B$. Fix an arbitrary ball $B_{r}(x)\subset B$. If $r \geq \overline{r}$, then, using \eqref{eq boundsondenitiesfgphi}, we obtain
\begin{equation}\label{eq sigmaphimin1fst-A}
P_h(E; B_{r}(x))\leq \frac{P_h(E)}{\overline{r}^{N-1+\eta}}r^{N-1+\eta}.
\end{equation}
Assume now that $r<  \overline{r}$. Then, in view of  \eqref{def of overliner-A}, $B_{r}(x)$ cannot intersect both $B_{1}$ and $B_{2}$. Without loss of generality, we can assume that $B_{r}(x)\cap B_{1}=\emptyset$. Let $F \subset \mathbb{R}^{N}$ be a set of locally finite perimeter such that $F\Delta E \Subset B_{r}(x)$. Define 
\[
\varepsilon=V_{f}(E\cap B_{r}(x))-V_{f}(F\cap B_{r}(x)).
\] 
By \eqref{eq boundsondenitiesfgphi} and \eqref{def of overliner}, $|\varepsilon|<\overline{\varepsilon}$. By the $\varepsilon-\varepsilon^{\beta}$ property \cite{PratelliSaracco_2020}*{Theorem A}, where
\[
\beta=\frac{\alpha+(N-1)(1-\alpha)}{\alpha+N(1-\alpha)},
\]
there exists a set $H \subset \mathbb{R}^{N}$ such that $H\Delta E \Subset B_{1}$, $V_{f}(H)=V_{f}(E)+\varepsilon$ and 
\begin{equation}\label{eq e-eb-A}
P_h(H)\leq P_h(E)+C_{3}|\varepsilon|^{\beta}.
\end{equation}
Defining $\widetilde{E}=(H\setminus B_{r}(x))\cup (F\cap B_{r}(x))$, we observe that $V_{f}(\widetilde{E})=V_{f}(E)$. Moreover, since $E$ is an isoperimetric set, $P_h(E)\leq P_h(\widetilde{E})$. This, together with \eqref{eq e-eb-A}, yields 
\begin{equation*}
\begin{split}
P_h(E)&\leq P_h(H)+P_h(F; B_{r}(x))-P_h(E; B_{r}(x))\\
& \leq P_h(E)+C_{3}|\varepsilon|^{\beta}+P_h(F; B_{r}(x))-P_h(E; B_{r}(x)).
\end{split}
\end{equation*}
Consequently,
\begin{equation}\label{eq use e-eb}
P_h(E; B_{r}(x)) \leq P_h(F; B_{r}(x)) + C_{3}(M\omega_{N}r^{N})^{\beta},
\end{equation}
which implies
$$P_h(E; B_{r}(x)) \leq P_h(F; B_{r}(x)) + C_{3}(M \omega_{N}r^{N})^{\beta}.$$ Combining \eqref{eq sigmaphimin1fst-A} and \eqref{eq use e-eb} yields that $E$ is locally $(\eta, A)$-almost-minimal (see \eqref{almostminimal-A}), with $\eta=N\beta-(N-1)$. We conclude the proof by applying  Theorem \ref{maintheoremSimm}.
\end{proof}

\section{The comparison problem} \label{Section 3}
Let $E$ be a solution to the isoperimetric problem \eqref{min} with densities $(f,h)$ defining, respectively, the weighted volume and the anisotropic perimeter. We assume that $h :\mathbb{R}^{N}\times \mathbb{S}^{N-1}\to (0, +\infty)$ satisfies one of the following conditions: 
\begin{itemize}
\item  $h(x,\nu)=g(x) \Phi(\nu)$, where $g \in C^{0,\alpha}(\mathbb{R}^{N}; (0,+\infty))$ for some $\alpha \in (0,1)$ and $\Phi$ is a uniformly elliptic integrand (see Definition~\ref{def of uniformly elliptic integrand});
\item  $h(x, \nu)=\langle A(x) \nu, \nu \rangle^{1/2}$, where $A\in C^{0,\alpha}(\mathbb{R}^{N}; \mathrm{Sym}(N))$ satisfies \eqref{uniform-ell} and \eqref{Holder norm ineq}. 
\end{itemize}
We also assume that  $f \in C(\mathbb{R}^{N}; (0, +\infty))\cap L^{\infty}(\mathbb{R}^{N})$. Then, 
according to Propositions~\ref{theorem initial regularity product} and \ref{theorem reganisotropicellippar-A}, locally around each \emph{regular} point, the boundary of the set $E$ is the graph of a function $u$ of class $C^{1,\sigma}$, where $\sigma$ is given by \eqref{eq regularityexponentsigma} in the case $h(x,\nu)=g(x) \Phi(\nu)$, and by \eqref{sigma-for-A}  in the case $h(x, \nu)=\langle A(x) \nu, \nu \rangle^{1/2}$. Up to a translation and a rotation of coordinates, we can assume that $u$ is defined on $\smash{\overline{B}_{R_{0}}}$ for some $R_{0} \in (0,1)$ and $u \in C^{1,\sigma}(\overline{B}_{R_{0}})$. For each $T>0$, we define the cylinder 
\begin{equation}\label{eq cylinder C_T}
\mathscr{C}_{T}:=\smash{\overline{B}_{R_{0}}}\times [u(0^{\prime})-T, u(0^{\prime})+T].
\end{equation}
By choosing $R_{0}=R_{0}(T) \in (0,1)$ sufficiently small, we may assume that 
\begin{equation}\label{eq cap constraints u}
u(0^{\prime})-T/2 \leq u \leq u(0^{\prime})+T/2 \quad \text{on}\quad \smash{\overline{B}_{R_{0}}}.
\end{equation}
For each $R \in (0, R_{0}]$, define the class of Sobolev functions
\begin{equation}\label{eq admclisoplocal}
\mathscr{A}_{T}:=\{w \in W^{1,2}(B_{R}): w-u \in W^{1,2}_{0}(B_{R})\,\ \text{and}\,\ (x^{\prime}, w(x^{\prime})) \in \mathscr{C}_{T}\,\ \text{for a.e.}\,\ x^{\prime}\in B_{R}\}.
\end{equation}
We shall assume that $T>0$ and $R_{0} \in (0,1)$ are sufficiently small so that, for each $R \in (0, R_{0}]$, $u$ minimizes the following functional
\[
w \in \mathscr{A}_{T} \mapsto \int_{B_{R}}h\Bigl(x^{\prime}, w(x^{\prime}), \frac{(-Dw(x^{\prime}), 1)}{\sqrt{1+|Dw(x^{\prime})|^{2}}}\Bigr)\sqrt{1+|Dw(x^{\prime})|^{2}}\diff x^{\prime}
\]
under the volume constraint
\begin{equation}\label{eq volume constraint}
\int_{B_{R}}\diff x^{\prime} \int_{0}^{w(x^{\prime})}f(x^{\prime}, t) \diff t = m
\end{equation}
for some $m \in \mathbb{R}$. Since for any $x \in \mathbb{R}^{N}$, $t>0$, and $\nu \in \mathbb{S}^{N-1}$, $h(x, t\nu)=th(x,\nu)$ (see Definition~\ref{def of uniformly elliptic integrand}~\ref{assert 1}), we extend $h$ to $\mathbb{R}^{N}\times \mathbb{R}^{N}$ by the positive $1$-homogeneity of $h$ with respect to the second variable. We keep the same notation for this extension.  Then $u$ minimizes the functional 
\begin{equation}\label{eq inconstisoperproblemforu}
w \in  \mathscr{A}_{T} \mapsto \int_{B_{R}}h(x^{\prime}, w(x^{\prime}), (-Dw(x^{\prime}), 1)) \diff x^{\prime}
\end{equation}
under \eqref{eq volume constraint}. 

Inasmuch as $f \in C(\mathbb{R}^{N}; (0+\infty))$, there exists a constant $M>0$ such that 
\begin{equation}\label{eq 01estonhtau}
\frac{1}{M} \leq f \leq M \quad \text{on} \quad \mathscr{C}_{T}.
\end{equation}
We also observe that $f$  is uniformly continuous on the cylinder $\mathscr{C}_{T}$, and hence it has a (minimal) modulus of continuity $\omega: [0, \diam(\mathscr{C}_{T})]\to [0,+\infty)$. In particular, for each $t \in [0, \diam(\mathscr{C}_{T})]$, 
\begin{equation}\label{eq minmodulusofcontinuityoff}
\omega(t)=\max\{|f(x)-f(y)| : x, y \in \mathscr{C}_{T},  |x-y|\leq t\}. 
\end{equation}
Inasmuch as $\mathscr{C}_{T}$ is convex, we may assume that $\omega$ is subadditive. We also assume that $\omega(\diam(\mathscr{C}_{T})) \leq 1$. Since $u \in C^{1, \sigma}(\smash{\overline{B}_{R_{0}}})$, there exists a constant $K>0$ such that $\|Du\|_{C(\smash{\overline{B}_{R_{0}}})}\leq K$.

The heuristic idea behind the proof of the improved regularity of $u$ consists in rewriting the isoperimetric problem aiming at minimize \eqref{eq inconstisoperproblemforu} under \eqref{eq volume constraint} as an unconstrained problem by introducing a Lagrange multiplier. The main obstruction to establishing the Euler–Lagrange equation that would be satisfied by $u$ is that the function $h$ is merely H\"older continuous with respect to the spatial variable. To overcome this difficulty, as has already been successfully done in \cite{BCS_2023} for a H\"older continuous perimeter density depending only on the spatial variable, we introduce a suitable comparison problem by retaining the original density only in the volume constraint. We can then write the associated Euler-Lagrange equation for the solution to the comparison problem. We subsequently combine the initial regularity estimate for this solution, established in \cite{GG1} and improved in the present paper, with estimates on the Lagrange multiplier, which follow from the initial regularity of $u$ and the volume constraint. As a consequence, we deduce the improved regularity of $u$.
Let us make this argument more precise. To this end, we distinguish between the two cases.
\subsection{The case $h(x,\nu)=g(x) \Phi(\nu)$}
In this setting, \eqref{eq inconstisoperproblemforu}  has the form
\[
w \in \mathscr{A}_{T} \mapsto \int_{B_{R}}g(x^{\prime}, w(x^{\prime})) \Phi(-Dw(x^{\prime}), 1) \diff x^{\prime}
\]
(see \eqref{eq admclisoplocal}). We define $a_{\Phi}(x^{\prime})=\Phi(-x^{\prime}, 1)$ for each $x^{\prime} \in \mathbb{R}^{N-1}$. Next, our aim is to construct a smooth and strongly convex function $a_{K, \Phi}:\mathbb{R}^{N-1}\to (0, +\infty)$ such that $a_{K, \Phi}\geq a_{\Phi}$ and $a_{K, \Phi}(x^{\prime})=a_{\Phi}(x^{\prime})$  if $|x^{\prime}| \leq K$. According to the assertions \ref{assert 1} and \ref{assert 2} of Definition~\ref{def of uniformly elliptic integrand}, $a_{\Phi} \in C^{2}(\mathbb{R}^{N-1})$. In particular, for any $x^{\prime}, \xi^{\prime}, \eta^{\prime} \in \mathbb{R}^{N-1}$, setting $F(x^{\prime}):=(-x^{\prime},1)$, we have
\begin{equation}\label{eq snddiffofaphi}
\begin{split}
D^{2}a_{\Phi}(x^{\prime})[\xi^{\prime}, \eta^{\prime}]&=D^{2}(\Phi\circ F)(x^{\prime})[\xi^{\prime}, \eta^{\prime}]\\
&=D^{2}_{x}\Phi(F(x^{\prime}))[DF(x^{\prime})[\xi^{\prime}], DF(x^{\prime})[\eta^{\prime}]]\\
&=D^{2}_{x}\Phi(-x^{\prime},1)[(-\xi^{\prime},0), (-\eta^{\prime}, 0)]\\
&=D^{2}_{x}\Phi(-x^{\prime},1)[(\xi^{\prime},0), (\eta^{\prime}, 0)],
\end{split}
\end{equation}
where $DF \equiv (-\mathrm{Id}^{\prime}, 0)^{\mathrm{T}}$ is the $N\times (N-1)$ matrix whose first $N-1$ rows form the negative $(N-1)\times (N-1)$ identity matrix $-\mathrm{Id}^{\prime}$ and whose last row is zero. This, together with Definition~\ref{def of uniformly elliptic integrand}~\ref{assert 4}, implies that 
\begin{equation}\label{eq locunifconvofanisotropy}
\begin{split}
\langle D^{2}a_{\Phi}(x^{\prime}) \xi^{\prime},  \xi^{\prime} \rangle &\geq \frac{1}{\Lambda \sqrt{1+|x^{\prime}|^{2}}}\Bigl|(\xi^{\prime},0) + \frac{\langle \xi^{\prime}, x^{\prime}\rangle}{\sqrt{1+|x^{\prime}|^{2}}} \frac{(-x^{\prime},1)}{\sqrt{1+|x^{\prime}|^{2}}}\Bigr|^{2}\\
& =  \frac{1}{\Lambda \sqrt{1+|x^{\prime}|^{2}}}\Bigl( |\xi'|^2-\frac{\langle \xi',x'\rangle^2}{1+|x'|^2}\Bigr)\\
& = \frac{1}{\Lambda \sqrt{1+|x^{\prime}|^{2}}}\Bigl(\frac{|\xi'|^2 + |\xi^{\prime}|^{2}|x^{\prime}|^{2}-\langle \xi',x'\rangle^2}{1+|x'|^2}\Bigr)\\
& \geq \frac{|\xi^{\prime}|^{2}}{\Lambda (1+|x^{\prime}|^{2})^{3/2}},
\end{split}
\end{equation}
where the last estimate comes from the Cauchy-Schwarz inequality. Let $\varepsilon>0$ and $\chi \in C^{\infty}_{c}(\mathbb{R}^{N-1})$ be such that $\chi=0$ on $B_{K}$, $\chi=1$ on $B_{2K}^{c}$, $\|D\chi\|_{L^{\infty}(\mathbb{R}^{N-1})}\leq 2/K$. For each $x^{\prime} \in \mathbb{R}^{N-1}$, we define 
\[
a_{\varepsilon, \Phi}(x^{\prime})=(1-\varepsilon \chi(x^{\prime}))a_{\Phi}(x^{\prime})+\varepsilon\chi(x^{\prime})|x^{\prime}|^{2}.
\]
Then 
\begin{equation}\label{eq fstderofaepsilonphi}
Da_{\varepsilon, \Phi}(x^{\prime})=-\varepsilon D\chi(x^{\prime})a_{\Phi}(x^{\prime})+(1-\varepsilon \chi(x^{\prime}))Da_{\Phi}(x^{\prime}) + \varepsilon D\chi(x^{\prime})|x^{\prime}|^{2} + 2\varepsilon\chi(x^{\prime})x^{\prime},
\end{equation}
\begin{equation}\label{hess-aesp}
\begin{split}
D^{2}a_{\varepsilon, \Phi}(x^{\prime})=(1&-\varepsilon \chi(x^{\prime}))D^{2}a_{\Phi}(x^{\prime}) -\varepsilon D^{2}\chi(x^{\prime})a_{\Phi}(x^{\prime})- \varepsilon(D\chi(x^{\prime})\otimes Da_{\Phi}(x^{\prime})+Da_{\Phi}(x^{\prime})\otimes D\chi(x^{\prime}))\\ & + \varepsilon D^{2}\chi(x^{\prime})|x^{\prime}|^{2}+ 2\varepsilon(D\chi(x^{\prime})\otimes x^{\prime}+ x^{\prime}\otimes D\chi(x^{\prime})) + 2 \varepsilon \chi(x^{\prime}) \mathrm{Id}^{\prime}.
\end{split}
\end{equation}
Taking into account \eqref{eq snddiffofaphi}, \eqref{eq locunifconvofanisotropy}, \eqref{eq fstderofaepsilonphi}, \eqref{hess-aesp}, the definition of $\chi$ and the assertions \ref{assert 1},~\ref{assert 3} of Definition~\ref{def of uniformly elliptic integrand}, by increasing $K$ if necessary, we deduce that there exist constants $c_{K}=c_{K}(K, \Lambda)>0$, $\mu=\mu(K, \Lambda)>0$ and $L=L(K, \Lambda, N)>0$ such that, defining
\begin{equation}\label{eq defn of akproduct}
a_{K, \Phi}(x^{\prime})=(1-c_{K} \chi(x^{\prime}))a_{\Phi}(x^{\prime})+c_{K}\chi(x^{\prime})|x^{\prime}|^{2},
\end{equation}
for any $x^{\prime}, \widetilde{x}^{\prime}, \xi^{\prime} \in \mathbb{R}^{N-1}$, we have that $a_{K, \Phi}(x^{\prime}) \geq a_{\Phi}(x^{\prime})$, 
\begin{equation}\label{eq ellipticak}
\langle D^{2}a_{K,\Phi}(x^{\prime}) \xi^{\prime}, \xi^{\prime} \rangle  \geq \mu |\xi^{\prime}|^{2} 
\end{equation}
and 
\begin{equation}\label{eq estonhessproduct}
\frac{|Da_{K,\Phi}(x^{\prime})|}{1+|x^{\prime}|} + |D^{2}a_{K,\Phi}(x^{\prime})|+\frac{|D^{2}a_{K,\Phi}(x^{\prime})-D^{2}a_{K,\Phi}(\widetilde{x}^{\prime})|}{|x^{\prime}-\widetilde{x}^{\prime}|}\leq L.
\end{equation}
Altogether, we have constructed a smooth and strongly convex function $a_{K,\Phi}:\mathbb{R}^{N-1}\to (0, +\infty)$ such that $a_{K, \Phi}\geq a_{\Phi}$ and $a_{K, \Phi}(x^{\prime})=a_{\Phi}(x^{\prime})$  if $|x^{\prime}| \leq K$. 
The strong convexity of $a_{K, \Phi}$ means that for any $x^{\prime}_{1}, x^{\prime}_{2} \in \mathbb{R}^{N-1}$, 
\begin{equation}\label{eq convexitypropak}
a_{K, \Phi}(x^{\prime}_{2}) \geq a_{K, \Phi}(x^{\prime}_{1}) + \langle D a_{K, \Phi}(x^{\prime}_{1}), x^{\prime}_{2}-x^{\prime}_{1} \rangle  + \frac{\mu}{2}|x^{\prime}_{2}-x^{\prime}_{1}|^{2},
\end{equation}
which is equivalent to the ellipticity condition \eqref{eq ellipticak}.
 Since $a_{\Phi} \leq a_{K, \Phi}$, $\|Du\|_{C(\smash{\overline{B}_{R}})} \leq K$ and $a_{K, \Phi}=a_{\Phi}$ on $B_{K}$,  $u$ minimizes  the functional
\begin{equation}\label{eq defofisoper1}
w \in \mathscr{A}_{T} \mapsto \int_{B_{R}}g(x^{\prime}, w(x^{\prime}))a_{K, \Phi}(Dw) \diff x^{\prime}
\end{equation}
under 
\begin{equation}\label{eq defofisoper2}
\int_{B_{R}}  \int_{0}^{w(x^{\prime})} f(x^{\prime}, t) \diff t \diff x^{\prime} = \int_{B_{R}}\int_{0}^{u(x^{\prime})} f(x^{\prime}, t) \diff t \diff x^{\prime}
\end{equation}
(see \eqref{eq admclisoplocal}). This \emph{original} problem has a comparison problem, which consists in minimizing the functional 
\begin{equation}\label{eq functionalconstr}
w \in u+ W^{1,2}_{0}(B_{R}) \mapsto \int_{B_{R}}a_{K, \Phi}(Dw) \diff x^{\prime}
\end{equation}
under  \eqref{eq defofisoper2}. The comparison problem has a solution. 
\begin{lemma}\label{lemma existmincomp}
The functional \eqref{eq functionalconstr} admits a minimizer $v \in W^{1,2}(B_{R})$ under \eqref{eq defofisoper2}. Moreover, there exists a constant $\lambda \in \mathbb{R}$ such that $v$ is a weak solution to the Dirichlet problem 
\begin{equation}\label{eq Dirichletproblemforsolofcomp}
\begin{cases}
\mathrm{div}(Da_{K, \Phi}(Dv)) =   \lambda f(\cdot, v) \,\ \text{in} \,\ B_{R},\\
v  - u \in W^{1,2}_{0}(B_{R}),
\end{cases}
\end{equation}
which means that 
\begin{equation}\label{eq Euler-Lagrange for comp}
\int_{B_{R}}\langle Da_{K, \Phi}(Dv), D\varphi  \rangle \diff x^{\prime} + \lambda \int_{B_{R}}f(x^{\prime}, v)\varphi \diff x^{\prime}=0
\end{equation}
for each $\varphi \in W^{1,2}_{0}(B_{R})$.  Equivalently, the function $v$ is a unique minimizer of the functional 
\begin{equation}\label{eq minproblemforv}
w \in u + W^{1,2}_{0}(B_{R}) \mapsto \int_{B_{R}}a_{K, \Phi}(Dw) \diff x^{\prime} + \lambda \int_{B_{R}}f(x^{\prime}, v) w \diff x^{\prime}.
\end{equation}
\end{lemma}
\begin{proof}
The proof of the existence comes by using the direct method in the calculus of variations and the fact that $f\in L^{\infty}(\mathbb{R}^{N})$, the latter being used to ensure that a  limit of a minimizing sequence satisfies \eqref{eq defofisoper2}. Since $a_{K, \Phi} \in C^{2}(\mathbb{R}^{N-1})$, $f \in C(\mathbb{R}^{N})$ and the constraint \eqref{eq defofisoper2} is of isoperimetric type, there exists a Lagrange multiplier $\lambda \in \mathbb{R}$ such that \eqref{eq Euler-Lagrange for comp} holds. Using the strong convexity of $a_{K, \Phi}$ (see \eqref{eq convexitypropak}) and \eqref{eq Euler-Lagrange for comp}, one observes that $v$ is a unique minimizer of \eqref{eq minproblemforv}. Conversely, computing the first variation of \eqref{eq minproblemforv} at $v$ yields \eqref{eq Euler-Lagrange for comp}. This completes the proof of Lemma~\ref{lemma existmincomp}.
\end{proof}
{\begin{rem}\label{existence-holder}
The existence of a minimizer  for the functional \eqref{eq functionalconstr}, under the volume constraint \eqref{eq defofisoper2}, can be obtained, again using the direct method in the calculus of variations, also under the assumption $f\in C^{0,\gamma}(\mathbb R^N;(0,+\infty))$.
\end{rem}}

\begin{rem}\label{rem uniformL2estimproduct} In view of \eqref{eq defn of akproduct}, Definition~\ref{def of uniformly elliptic integrand}~\ref{assert 1}, the facts that $v$ is a minimizer of \eqref{eq functionalconstr} under \eqref{eq defofisoper2}, $\|Du\|_{C(\smash{\overline{B}_{R}})} \leq K$ and $a_{K,\Phi}=a_{\Phi}$ on $B_{K}$, the following chain of estimates holds
\begin{equation*}
\int_{B_{R}}|Dv|^{2} \diff x^{\prime} \leq  C_{1}\int_{B_{R}}a_{K, \Phi}(Dv)\diff x^{\prime} \leq C_{1}\int_{B_{R}}a_{K, \Phi}(Du)\diff x^{\prime} =C_{1} \int_{B_{R}}a_{\Phi}(Du)\diff x^{\prime} \leq CR^{N-1},
\end{equation*}
where $a_{\Phi}(Du)=\sqrt{1+|Du|^{2}}\Phi\Bigl(\frac{-Du, 1}{\sqrt{1+|Du|^{2}}}\Bigr) \leq \Lambda\sqrt{1+K^{2}}$ and $C=C(K,\Lambda, N)>0$. 
\end{rem}

\subsection{The case $h(x,\nu)=\langle A(x)\nu, \nu\rangle^{1/2}$} In this setting, \eqref{eq inconstisoperproblemforu} has the form
\begin{equation}\label{eq anperfunctmatrixA}
w \in \mathscr{A}_{T} \mapsto \int_{B_{R}}\langle A(x',w(x'))(-Dw(x^{\prime}),1),(-Dw(x^{\prime}),1)\rangle^{1/2}\diff x^{\prime}
\end{equation}
(see \eqref{eq admclisoplocal}). Let us now consider the following positive 1-homogeneous function $H:\mathbb{R}^N\to [0,+\infty)$ defined by
\begin{equation*}
    H(x):=\langle A_0 \,x,x\rangle^{1/2},
\end{equation*} where we set $A_0:=A(0^{\prime},u(0^{\prime}))$. Assumption \eqref{uniform-ell} ensures that \ref{assert 3} of Definition \ref{def of uniformly elliptic integrand} is satisfied and, since the ellipsoid $$\mathcal{N}=\{x\in \mathbb{R}^N:\ H(x)<1\}$$ is uniformly convex (i.e., the principal curvatures of its boundary $\partial \mathcal{N}$ are bounded away from zero), by \cite{CFV14}*{Appendix A} (see also \cite{CFV16}*{Section 6}) we have that 
\begin{equation*}
\langle D^2_{x}H(x)\, \xi, \xi\rangle \ge \kappa |\xi|^2 \mbox{ for any } x \in \partial \mathcal{N}, \, \xi \in \nabla H(x)^\perp,
\end{equation*}
for some $\kappa > 0$, which by homogeneity reads as condition \ref{assert 4} of Definition~\ref{def of uniformly elliptic integrand}. Hence, the map $H$ is a uniformly elliptic integrand of Definition~\ref{def of uniformly elliptic integrand}. 
For each $x^{\prime} \in \mathbb{R}^{N-1}$, we set 
$$a_A(x^{\prime})=\langle A(0^{\prime},u(0^{\prime}))(-x^\prime,1),(-x^\prime,1)\rangle^{1/2}=H(-x^\prime ,1).$$ Then, if $\chi \in C^{\infty}_{c}(\mathbb{R}^{N-1})$ is a cut-off function such that $\chi=0$ on $B_{K}$, $\chi=1$ on $B_{2K}^{c}$, taking into account \eqref{eq snddiffofaphi}, \eqref{eq locunifconvofanisotropy}, \eqref{eq fstderofaepsilonphi} and \eqref{hess-aesp}, there exist some constants $c_{K}>0$, $\mu>0$ and $L>0$ such that, defining
\begin{equation}\label{eq defn of akproduct-A}
a_{K, A}(x^{\prime})=(1-c_{K} \chi(x^{\prime}))a_{A}(x^{\prime})+c_{K}\chi(x^{\prime})|x^{\prime}|^{2},
\end{equation}
we observe that \eqref{eq estonhessproduct} and \eqref{eq convexitypropak} hold with $a_{K, \Phi}$ replaced by $a_{K, A}$.  

Moreover, by construction we have $a_{K,A}\geq a_{A}$ and $a_{K,A}(x^{\prime})=a_{A}(x^{\prime})$  if $|x^{\prime}| \leq K$. Thus, we arrive at  the comparison problem of minimizing the following functional 
\begin{equation*}
w \in u + W^{1,2}_{0}(B_{R}) \mapsto \int_{B_{R}}a_{K, A}(Dw) \diff x^{\prime}
\end{equation*}
under
\begin{equation}\label{eq isoperconstrcomp-A}
\int_{B_{R}}  \int_{0}^{w(x^{\prime})} f(x^{\prime}, t) \diff t \diff x^{\prime} = \int_{B_{R}}\int_{0}^{u(x^{\prime})} f(x^{\prime}, t) \diff t \diff x^{\prime}. 
\end{equation}
As in the proof of Lemma~\ref{lemma existmincomp}, we observe that the above comparison problem admits a solution $v \in W^{1,2}(B_{R})$ which solves \eqref{eq Euler-Lagrange for comp} with $a_{K, \Phi}$ replaced by $a_{K, A}$ for some $\lambda \in \mathbb{R}$. 
Moreover,
\begin{equation}\label{eq estimondirevermatrix}
\int_{B_{R}}|Dv|^{2} \diff x^{\prime}  \leq CR^{N-1}
\end{equation}
for some $C=C(K, \Lambda_{A}, N)>0$, where $\Lambda_{A}>0$ satisfies \eqref{uniform-ell}.
\section{Decay estimates for the comparison problem} \label{Section 4}
In the previous section, we showed that, for both types of perimeter densities considered in this paper, the minimizer $v \in W^{1,2}(B_{R})$ of the comparison problem solves the following Dirichlet problem
\begin{equation}\label{eq generalDirichletproblem}
\begin{cases}
\mathrm{div}(Da(Dv)) =   \lambda f(\cdot, v) \,\ \text{in} \,\ B_{R},\\
v  - u \in W^{1,2}_{0}(B_{R}),
\end{cases}
\end{equation}
which means that 
\begin{equation}\label{eq weaksoltoDirichletgeneral}
\int_{B_{R}}\langle Da(Dv), D\varphi  \rangle \diff x^{\prime} + \lambda \int_{B_{R}}f(x^{\prime}, v)\varphi \diff x^{\prime}=0
\end{equation}
for each $\varphi \in W^{1,2}_{0}(B_{R})$, where $a \in C^{2}(\mathbb{R}^{N-1})$ satisfies the following conditions: there exist $\mu, L>0$ such that for any $x^{\prime}, \widetilde{x}^{\prime}, \xi^{\prime} \in \mathbb{R}^{N-1}$, 
\begin{equation}\label{eq ellipticityofagen}
\langle D^{2}a(x^{\prime})\xi^{\prime}, \xi^{\prime} \rangle \geq \mu |\xi^{\prime}|^{2}
\end{equation}
and
\begin{equation}\label{eq estonhessofa}
\frac{|Da(x^{\prime})|}{1+|x^{\prime}|} + |D^{2}a(x^{\prime})|+\frac{|D^{2}a(x^{\prime})-D^{2}a(\widetilde{x}^{\prime})|}{|x^{\prime}-\widetilde{x}^{\prime}|}\leq L.
\end{equation}
We recall that $f \in C(\mathbb{R}^{N}; (0, +\infty))\cap L^{\infty}(\mathbb{R}^{N})$ fulfills \eqref{eq 01estonhtau}, has a modulus of continuity $\omega$ defined in \eqref{eq minmodulusofcontinuityoff}, and that $u \in C^{1, \sigma}(\smash{\overline{B}_{R_{0}}})$ satisfies \eqref{eq cap constraints u}, $0<R\leq R_{0}<1$  and $\|Du\|_{C(\smash{\overline{B}_{R_{0}}})}\leq K$.

It is worth mentioning that if $w \in L^{1}_{\loc}(\mathbb{R}^{N-1}; \mathbb{R}^{N-1})$, then for a bounded measurable set $U\subset \mathbb{R}^{N-1}$, 
\begin{equation}\label{eq variance min}
\min_{c \in \mathbb{R}^{N-1}}\int_{U}|w-c|^{2}\diff x^{\prime}=\int_{U}|w-(w)_{U}|^{2}\diff x^{\prime}
\end{equation}
(see, for instance, \cite[Exercise~5.10]{GM2012}), and hence 
\begin{equation}\label{eq monotonicity variance}
r \mapsto \int_{B_{r}(x_{0}^{\prime})}|w-(w)_{B_{r}(x^{\prime}_{0})}|^{2} \diff x^{\prime}
\end{equation}
is nondecreasing for each $x^{\prime}_{0}\in \mathbb{R}^{N-1}$. 

\subsection{Initial regularity estimates from the Euler–Lagrange equation}
The following lemma describes the global regularity properties of a solution to \eqref{eq generalDirichletproblem}.
\begin{prop}\label{lemma propregofv}
Let $v \in u+W^{1,2}_{0}(B_{R})$ be a solution to \eqref{eq generalDirichletproblem}. 
Assume that there exists a constant $C_{0}>0$ such that
\begin{equation}\label{eq estonl2normofderofvee}
\int_{B_{R}}|Dv|^{2} \diff x^{\prime} \leq C_{0}R^{N-1}.
\end{equation} 
Then the following assertions hold. 
\begin{enumerate}[label=(\roman*)]
\item \label{1st item initial reg for v} There exist $\smash{\overline{R}_{*}}=\smash{\overline{R}_{*}}(C_{0}, K, M, N, R_{0}, T, \omega, \|f\|_{L^{\infty}(\mathbb{R}^{N})}) \in (0,R_{0}]$  and $C=C(C_{0}, L, M, N)>0$ such that if $0<R  \leq \smash{\overline{R}_{*}}$, then 
\begin{equation}\label{eq thefirstestimoflambda}
|\lambda| \leq CR^{-1},
\end{equation}
where $M>0$ and $L>0$ satisfy \eqref{eq 01estonhtau} and \eqref{eq estonhessofa}, respectively;  $\omega$ is defined in \eqref{eq minmodulusofcontinuityoff}. 
\item \label{2item initial reg for v} We have $v\in C^{1,\sigma}(\smash{\overline{B}_{R}})$. If $0<R \leq \smash{\overline{R}_{*}}$, then there exists a constant  \[C=C(C_{0}, L, M, N, \mu, \sigma, \|f\|_{L^{\infty}(\mathbb{R}^{N})}, \|Du\|_{C^{0,\sigma}(\smash{\overline{B}_{R_{0}}})})>0\] such that
\begin{equation}\label{eq regularityestimforvcomp}
\|Dv\|_{C(\smash{\overline{B}_{R}})} + R^{\sigma}[Dv]_{C^{0,\sigma}(\smash{\overline{B}_{R}})} \leq C,
\end{equation}
where $\mu$ satisfies \eqref{eq ellipticityofagen}. 
\item \label{cap constraints and decay} There exists $R_{*} \in (0, \smash{\overline{R}_{*}}]$ such that if $0<R\leq R_{*}$, then, for each $x^{\prime} \in \smash{\overline{B}_{R}}$,
\begin{equation}\label{eq cap constraints for v}
(x^{\prime}, v(x^{\prime})) \in \mathscr{C}_{T},
\end{equation}
where $\mathscr{C}_{T}$ is defined in \eqref{eq cylinder C_T}. Moreover, if $0<R\leq R_{*}$, $B_{\varrho}(x_{0}^{\prime}) \subset B_{R}$ and $0<r\leq t \leq \varrho$, then 
\begin{equation}\label{eq initialdecayduetoGGplusgainfromf}
\begin{split}
\int_{B_{r}(x^{\prime}_{0})}& |Dv-(Dv)_{B_{r}(x^{\prime}_{0})}|^{2}\diff x^{\prime} \\&   \leq C \Bigl(\frac{r}{t}\Bigr)^{2}\Bigl(\Bigl(\frac{r}{t}\Bigr)^{N-1}+\left(\frac{t}{\varrho}\right)^{2\sigma}\Bigr) \int_{B_{t}(x^{\prime}_{0})}|Dv-(Dv)_{B_{t}(x^{\prime}_{0})}|^{2} \diff x^{\prime} + C\lambda^{2}\varrho^{N+1}\omega^{2}(\varrho),
\end{split}
\end{equation}
where $C=C(C_{0}, L, M, N, \mu, \sigma, \|f\|_{L^{\infty}(\mathbb{R}^{N})}, \|Du\|_{C^{0,\sigma}(\smash{\overline{B}_{R_{0}}})})>0$.
\end{enumerate}
\end{prop}
\begin{rem}\label{rem improvement when f is H} If $\gamma \in (0,1)$ and $f \in C^{0,\gamma}(\mathbb{R}^{N}; (0,+\infty))$, {by Remark \ref{existence-holder}, a solution $v$ to \eqref{eq generalDirichletproblem} exists.}
Moreover, in view of \cite[Lemma~3.3]{BCS_2023}, one observes that there exist $\smash{\overline{R}_{*}}=\smash{\overline{R}_{*}}(C_{0}, M, N, R_{0}, \gamma, [f]_{C^{0,\gamma}(\mathbb{R}^{N})}, \|Du\|_{C(\smash{\overline{B}_{R_{0}}})}) \in (0,R_{0}]$ and $C=C(C_{0}, L, M, N)>0$ such that if $0<R\leq \smash{\overline{R}_{*}}$, then $|\lambda| \leq CR^{-1}$. This, together with Lemma~\ref{lemma boundedness}, implies that $\|v-u\|_{L^{\infty}(B_{R})} \leq \widetilde{C}R$, where $\widetilde{C}=\widetilde{C}(C_{0}, L, M, N,  \gamma, \mu, [f]_{C^{0, \gamma}(\mathbb{R}^{N})}, \|Du\|_{C(\smash{\overline{B}_{R_{0}}})})>0$ if $N\geq 3$ and $\widetilde{C}=\widetilde{C}(C_{0}, L, M, N, \|Du\|_{C(\smash{\overline{B}_{R_{0}}})})>0$ if $N=2$. Thus, we may choose $R_{*} \in (0, \smash{\overline{R}_{*}}]$ such that if $0<R\leq R_{*}$, then $(x^{\prime}, v(x^{\prime})) \in \mathscr{C}_{T}$ for each $x^{\prime} \in \smash{\overline{B}_{R}}$, and hence $\|f(\cdot,v)\|_{L^{\infty}(B_{R})} \leq M$. Next, proceeding as in Steps 2 and 3 of the proof of Proposition~\ref{lemma propregofv}, we obtain the estimates of the same type as \eqref{eq regularityestimforvcomp} and \eqref{eq initialdecayduetoGGplusgainfromf}, with the constants depending only on $C_{0}$, $L$, $M$, $N$,  $\gamma$, $\mu$, $\sigma$,  $[f]_{C^{0, \gamma}(\mathbb{R}^{N})}$ and $\|Du\|_{C^{0,\sigma}(\smash{\overline{B}_{R_{0}}})}$. Moreover, in \eqref{eq initialdecayduetoGGplusgainfromf}, we may choose $\omega(\varrho)=\varrho^{\gamma}$. 
\end{rem}
\begin{proof}[Proof of Proposition~\ref{lemma propregofv}]
Inasmuch as $v$ is a weak solution to the Dirichlet problem \eqref{eq generalDirichletproblem}, setting 
\[
\widetilde{x}^{\prime}:=R^{-1}x^{\prime}, \quad \widetilde{v}(\widetilde{x}^{\prime}):=R^{-1}v(R\widetilde{x}^{\prime}), \quad \widetilde{u}(\widetilde{x}^{\prime}):=R^{-1}u(R\widetilde{x}^{\prime}), \quad \widetilde{\lambda}:=R\lambda, \quad \widetilde{f}(\widetilde{x}^{\prime}, \widetilde{t})=f(R\widetilde{x}^{\prime}, R\widetilde{t}),
\]
we observe that
\begin{equation}\label{eq rescaledDirichlet}
\begin{cases}
\mathrm{div}(Da(D\widetilde{v})) =  \widetilde{\lambda}\, \widetilde{f}(\cdot, \widetilde{v}) \,\ \text{in} \,\ B_{1}, \\
\widetilde{v} - \widetilde{u} \in W^{1,2}_{0}(B_{1}),
\end{cases}
\end{equation}
which means that
\begin{equation*}
\int_{B_{1}}\langle Da(D\widetilde{v}), D\varphi  \rangle \diff \widetilde{x}^{\prime} + \widetilde{\lambda} \int_{B_{1}}\widetilde{f}(\widetilde{x}^{\prime}, \widetilde{v}) \varphi \diff \widetilde{x}^{\prime}=0
\end{equation*}
for each $\varphi \in W^{1,2}_{0}(B_{1})$. \\
\noindent \emph{Step 1.} We estimate $|\widetilde{\lambda}|$. Let $\eta \in C^{\infty}(B_{1})$ be such that $0\leq \eta \leq 1$, $\eta=1$ on $B_{1/2}$, $\eta=0$ on $B^{c}_{1}$ and $|D\eta| \leq 4$. Taking into account \eqref{eq cap constraints u}, \eqref{eq 01estonhtau},  \eqref{eq estonhessofa}, \eqref{eq estonl2normofderofvee}, and using the Cauchy-Schwarz and Young inequalities, we have
\begin{equation}\label{eq estoflambda01}
\begin{split}
|\widetilde{\lambda}|&\le C_{1}\Bigl|\widetilde{\lambda} \int_{B_{1}} \widetilde{f}(\widetilde{x}^{\prime}, \widetilde{u}) \eta \diff \widetilde{x}^{\prime} \Bigr| \\
&\leq C_{1}|\widetilde{\lambda}| \Bigl| \int_{B_{1}}f(R \widetilde{x}^{\prime}, R\widetilde{u}) - f(R \widetilde{x}^{\prime}, R\widetilde{v})\diff \widetilde{x}^{\prime}\Bigr|  + C_{1} \Bigl|\int_{B_{1}} \langle Da(D\widetilde{v}), D \eta \rangle \diff \widetilde{x}^{\prime} \Bigr| \\
& \leq C_{1}|\widetilde{\lambda}| \int_{B_{1}}| f(R \widetilde{x}^{\prime}, R\widetilde{u}) - f(R \widetilde{x}^{\prime}, R\widetilde{v})| \diff \widetilde{x}^{\prime} + C_{1} L \int_{B_{1}}  (1+|D\widetilde{v}|) |D \eta|  \diff \widetilde{x}^{\prime}  \\
& \leq C_{1}|\widetilde{\lambda}| \int_{B_{1}}| f(R \widetilde{x}^{\prime}, R\widetilde{u}) - f(R \widetilde{x}^{\prime}, R\widetilde{v})| \diff \widetilde{x}^{\prime} + C_{2}, 
\end{split}
\end{equation}
where $C_{1}=C_{1}(M, N)>0$ and $C_{2}=C_{2}(C_{0}, L, M, N)>0$. For a sufficiently small constant  $a>0$ with respect to $T$, we denote $E^{+}_{a}=B_{1} \cap \{R|\widetilde{u} -\widetilde{v}| \geq a\}$ and $E^{-}_{a}=B_{1}\backslash E^{+}_{a}$. In view of \eqref{eq cap constraints u}, we choose $a \in (0,T)$ so that, for each $\widetilde{x}^{\prime} \in E^{-}_{a}$, we have
\begin{equation*}
u(0^{\prime})-T \leq R\widetilde{u}(\widetilde{x}^{\prime})-a < R\widetilde{v}(\widetilde{x}^{\prime})<R\widetilde{u}(\widetilde{x}^{\prime}) + a \leq u(0^{\prime})+T.
\end{equation*}
This implies that $(R\widetilde{x}^{\prime}, R\widetilde{v}) \in \mathscr{C}_{T}$ for each $\widetilde{x}^{\prime} \in E^{-}_{a}$ (see \eqref{eq cylinder C_T}). Then, by \eqref{eq minmodulusofcontinuityoff}, 
\begin{equation}\label{eq split1fstestlambda}
| f(R \widetilde{x}^{\prime}, R\widetilde{u}) - f(R \widetilde{x}^{\prime}, R\widetilde{v})| \leq \omega(a) 
\end{equation}
on $E^{-}_{a}$. 
On the other hand, since $f>0$ on $\mathbb{R}^{N}$, 
\begin{equation}\label{eq split2fstestlambda}
| f(R \widetilde{x}^{\prime}, R\widetilde{u}) - f(R \widetilde{x}^{\prime}, R\widetilde{v})| \leq \frac{1}{a} \|f\|_{L^{\infty}(\mathbb{R}^{N})}|R\widetilde{u} -R\widetilde{v}| 
\end{equation}
on $E^{+}_{a}$. In view of \eqref{eq estoflambda01}, \eqref{eq split1fstestlambda}, \eqref{eq split2fstestlambda} and by the Poincar\'e and Jensen inequalities, we have 
\begin{equation*}
\begin{split}
|\widetilde{\lambda}| &\leq \frac{C_{1}}{a}\|f\|_{L^{\infty}(\mathbb{R}^{N})}  |\widetilde{\lambda}| \int_{E^{+}_{a}} |R\widetilde{u} -R\widetilde{v}|\diff \widetilde{x}^{\prime} + C_{1}|\widetilde{\lambda}||E^{-}_{a}| \omega(a) +C_{2}\\
& \leq \frac{C_{3}}{a}R |\widetilde{\lambda}|\int_{B_{1}}|D\widetilde{u} - D\widetilde{v}|^{2} \diff \widetilde{x}^{\prime}+  C_{1}|\widetilde{\lambda}||E^{-}_{a}| \omega(a) +C_{2}\\
&\leq \frac{2C_{3}}{a}R |\widetilde{\lambda}| \int_{B_{1}}(|D\widetilde{u}|^{2} + |D\widetilde{v}|^{2}) \diff \widetilde{x}^{\prime}+  C_{1}|\widetilde{\lambda}||E^{-}_{a}| \omega(a) +C_{2}\\
& \leq \frac{C_{4}}{a}\smash{\overline{R}_{*}} |\widetilde{\lambda}| +  C_{1}|\widetilde{\lambda}||E^{-}_{a}| \omega(a) +C_{2},
\end{split}
\end{equation*}
where $C_{4}=C_{4}(C_{0}, K, M, N, \|f\|_{L^{\infty}(\mathbb{R}^{N})})>0$. The last estimate comes from the fact that $\|D\widetilde{u}\|_{L^{\infty}(B_{1})}\leq K$  and \eqref{eq estonl2normofderofvee}. Next, choosing $a \in (0,T)$ and $\smash{\overline{R}_{*}} \in (0, R_{0}]$ small enough so that $C_{1}|E^{-}_{a}| \omega(a) < \frac{1}{4}$ (recall that $\omega(t) \to 0$ as $t \to 0^{+}$) and  $\frac{C_{4}}{a}\smash{\overline{R}_{*}} < \frac{1}{4}$, we deduce that 
\begin{equation}\label{eq 1stestimonlmscale1}
|\widetilde{\lambda}|\leq 2C_{2}, 
\end{equation}
which implies that $|\lambda| \leq 2C_{2}R^{-1}$, namely \eqref{eq thefirstestimoflambda}. \\
\noindent \emph{Step 2.} We prove \eqref{eq regularityestimforvcomp}. Since $0<R\leq \smash{\overline{R}_{*}} \leq R_{0}<1$ and $u \in C^{1,\sigma}(\smash{\overline{B}_{R_{0}}})$, we have $\widetilde{u}\in C^{1,\sigma}(\smash{\overline{B}_{R_{0}/R}})$ and
\begin{equation}\label{eq Hust2rescaled}
\|D\widetilde{u}\|_{C(\smash{\overline{B}_{1}})} + [D\widetilde{u}]_{C^{0,\sigma}(\smash{\overline{B}_{1}})} = \|Du\|_{C(\smash{\overline{B}_{R}})} + R^{\sigma} [Du]_{C^{0,\sigma}(\smash{\overline{B}_{R}})} \leq \|Du\|_{C^{0,\sigma}(\smash{\overline{B}_{R_{0}}})}.
\end{equation}
Then, by  \eqref{eq rescaledDirichlet}, \eqref{eq ellipticityofagen}, \eqref{eq estonhessofa}, \eqref{eq 1stestimonlmscale1}, and \eqref{eq Hust2rescaled},  \cite[Theorem~A]{GG1} yields the following 
\[
\|D\widetilde{v}\|_{C(\smash{\overline{B}_{1}})} + [D\widetilde{v}]_{C^{0,\sigma}(\smash{\overline{B}_{1}})} \leq C_{5},
\]
where $C_{5}=C_{5}(C_{0}, L, M, N, \mu, \sigma, \|f\|_{L^{\infty}(\mathbb{R}^{N})}, \|Du\|_{C^{0,\sigma}(\smash{\overline{B}_{R_{0}}})})>0$. The estimate \eqref{eq regularityestimforvcomp} follows by rescaling. \\  
\noindent \emph{Step 3}. We prove \eqref{eq cap constraints for v} and \eqref{eq initialdecayduetoGGplusgainfromf}. In view of \eqref{eq regularityestimforvcomp} and the fact that $v=u$ on $\partial B_{R}$, we have
\begin{equation}\label{eq linftydistv-u}
\|v-u\|_{C(\smash{\overline{B}_{R}})} \leq \|Dv-Du\|_{C(\smash{\overline{B}_{R}})}R \leq C_{6}R,
\end{equation}
where $C_{6}=C_{6}(C_{0}, L, M, N, \mu, \sigma, \|f\|_{L^{\infty}(\mathbb{R}^{N})}, \|Du\|_{C^{0,\sigma}(\smash{\overline{B}_{R_{0}}})})>0$. Using the triangle inequality, \eqref{eq regularityestimforvcomp} and \eqref{eq linftydistv-u}, for each $x^{\prime} \in \smash{\overline{B}_{R}}$, we obtain
\begin{equation*}
\begin{split}
|v(x^{\prime})-u(0^{\prime})| &\leq |v(x^{\prime})-v(0^{\prime})| + |v(0^{\prime})-u(0^{\prime})|\\
& \leq \|Dv\|_{C(\smash{\overline{B}_{R}})}R+C_{6}R\\
& \leq C_{7}R,
\end{split}
\end{equation*}
which implies that 
\begin{equation*}
u(0^{\prime})-C_{7}R \leq v \leq u(0^{\prime}) +C_{7}R \quad \text{on} \quad \smash{\overline{B}_{R}},
\end{equation*}
where $C_{7}=C_{7}(C_{0}, L, M, N, \mu, \sigma, \|f\|_{L^{\infty}(\mathbb{R}^{N})}, \|Du\|_{C^{0,\sigma}(\smash{\overline{B}_{R_{0}}})})>0$. Choosing $R_{*} \in (0, \min\{T/C_{7}; \smash{\overline{R}_{*}}\}]$ yields then \eqref{eq cap constraints for v}. 

The proof of \eqref{eq initialdecayduetoGGplusgainfromf} uses \eqref{eq regularityestimforvcomp} and requires only a minor modification of the argument used by Giaquinta and Giusti to prove \cite[Theorem~A]{GG1}. 
Let $R \in (0, R_{*}]$ and $B_{\varrho}(x^{\prime}_{0}) \subset B_{R}$. In contrast to \cite{GG1}, where the homogeneous problem is considered in the first step, we begin with the following inhomogeneous problem
\begin{equation}\label{eq improvedestdir1}
\begin{cases}
\mathrm{div}(Da(Dw))= \lambda f(x_{0}^{\prime}, v(x^{\prime}_{0})) \,\ \text{in}\,\ B_{\varrho}(x^{\prime}_{0}),\\
w - v \in W^{1,2}_{0}(B_{\varrho}(x^{\prime}_{0})),
\end{cases}
\end{equation} 
which has a unique solution $w \in W^{1,2}(B_{\varrho}(x^{\prime}_{0}))$. Since $f \in C(\mathbb{R}^{N})$ and $v \in C^{1,\sigma}(\smash{\overline{B}_{R}})$ (see \ref{2item initial reg for v}), $f(x^{\prime}_{0}, v(x^{\prime}_{0}))$ is well defined. This modification will allow us to gain slightly more decay for the zeroth-order term in \eqref{eq generalDirichletproblem} by using the regularity properties of $f$. 
Let us now estimate $\|Dw-Dv\|_{L^{2}(B_{\varrho}(x^{\prime}_{0}))}$. Observe that 
\begin{equation}\label{eq FTCappliedtoDa}
Da(Dw)-Da(Dv)=\int_{0}^{1}D^{2}a(Dv+t(Dw-Dv))(Dw-Dv) \diff t.
\end{equation}
Using \eqref{eq ellipticityofagen}, \eqref{eq FTCappliedtoDa} and taking $w-v$, which is extended by zero on $B^{c}_{\varrho}(x^{\prime}_{0})$, as a test function in both \eqref{eq improvedestdir1} and \eqref{eq generalDirichletproblem}, we obtain
\begin{equation}\label{eq towardtheestimonL2dist}
\begin{split}
\mu \int_{B_{\varrho}(x^{\prime}_{0})} |Dw-Dv|^{2} \diff x^{\prime} &\leq  \int_{B_{\varrho}(x^{\prime}_{0})} \langle Da(Dw)-Da(Dv), Dw-Dv\rangle \diff x^{\prime} \\
& = \lambda \int_{B_{\varrho}(x^{\prime}_{0})}(f(x^{\prime}, v(x^{\prime}))-f(x^{\prime}_{0}, v(x^{\prime}_{0})))(w-v)\diff x^{\prime}\\
& \leq |\lambda| \int_{B_{\varrho}(x^{\prime}_{0})}\omega\Bigl(\sqrt{|x^{\prime}-x^{\prime}_{0}|^{2}+|v(x^{\prime})-v(x^{\prime}_{0})|^{2}}\Bigr)|w-v|\diff x^{\prime}\\
& \leq C_{8}|\lambda| \omega(\varrho) \int_{B_{\varrho}(x^{\prime}_{0})}|w-v|\diff x^{\prime}\\
& \leq C_{9}|\lambda| \varrho^{\frac{N-1}{2}}\omega(\varrho) \Bigl(\int_{B_{\varrho}(x^{\prime}_{0})}|w-v|^{2}\diff x^{\prime}\Bigr)^{1/2}\\
& \leq C_{10}|\lambda| \varrho^{1+\frac{N-1}{2}}\omega(\varrho) \Bigl(\int_{B_{\varrho}(x^{\prime}_{0})}|Dw-Dv|^{2}\diff x^{\prime}\Bigr)^{1/2}\\
& \leq C_{11}\lambda^{2}\varrho^{N+1}\omega^{2}(\varrho) + \frac{\mu}{2} \int_{B_{\varrho}(x^{\prime}_{0})} |Dw-Dv|^{2} \diff x^{\prime}, 
\end{split}
\end{equation}
and hence
\begin{equation}\label{eq 7591estonL2dist}
 \int_{B_{\varrho}(x^{\prime}_{0})} |Dw-Dv|^{2} \diff x^{\prime}  \leq C_{12}\lambda^{2}\varrho^{N+1}\omega^{2}(\varrho),
\end{equation}
where $C_{12}=C_{12}(C_{0}, L, M, N, \mu, \sigma, \|f\|_{L^{\infty}(\mathbb{R}^{N})}, \|Du\|_{C^{0,\sigma}(\smash{\overline{B}_{R_{0}}})})>0$. In \eqref{eq towardtheestimonL2dist} we have also used: \eqref{eq cap constraints for v} and \eqref{eq minmodulusofcontinuityoff}; \eqref{eq regularityestimforvcomp} and the fact that $\omega$ is nondecreasing and subadditive, implying that \[\omega\Bigl(\sqrt{|x^{\prime}-x^{\prime}_{0}|^{2}+|v(x^{\prime})-v(x^{\prime}_{0})|^{2}}\Bigr)\leq \omega\Bigl(\sqrt{\varrho^{2}+\|Dv\|^{2}_{L^{\infty}(B_{R})}\varrho^{2}}\Bigr) \leq C_{13} \omega(\varrho);\] the H\"older, Poincar\'e and Young inequalities. 

Recalling that $\omega(\diam(\mathscr{C}_{T}))\leq 1$ and using the triangle inequality, together with \eqref{eq 7591estonL2dist}, \eqref{eq thefirstestimoflambda}, \eqref{eq regularityestimforvcomp} and the fact that $\varrho \leq R$, we deduce the following
\begin{equation}\label{eq estonL2weightednormofdoubleu}
\begin{split}
\Bigl( \varrho^{1-N}\int_{B_{\varrho}(x^{\prime}_{0})} |Dw|^{2}\diff x^{\prime} \Bigr)^{1/2} & \leq \Bigl( \varrho^{1-N}\int_{B_{\varrho}(x^{\prime}_{0})}|Dv|^{2}\diff x^{\prime} \Bigr)^{1/2} +\Bigl( \varrho^{1-N}\int_{B_{\varrho}(x^{\prime}_{0})}|Dw-Dv|^{2}\diff x^{\prime} \Bigr)^{1/2} \\ & \leq C_{14},
\end{split}
\end{equation}
where $C_{14}=C_{14}(C_{0}, L, M, N, \mu, \sigma, \|f\|_{L^{\infty}(\mathbb{R}^{N})}, \|Du\|_{C^{0,\sigma}(\smash{\overline{B}_{R_{0}}})})>0$.

Using the \emph{difference quotient method} (see, for instance, \cite[Theorem~A.2]{Log16}), we observe that $v \in W^{2,2}_{\loc}(B_{R})$ and $w \in W^{2,2}_{\loc}(B_{\varrho}(x_{0}^{\prime}))$. For each $i \in \{1, \dotsc, N-1\}$, define $w_{i}:=\partial_{i} w$. Differentiating \eqref{eq improvedestdir1} gives 
\begin{equation}\label{eq homholdercoeffsndorder}
\mathrm{div}(D^{2}a(Dw)Dw_{i})=0 \,\ \text{in}\,\ B_{\varrho}(x^{\prime}_{0}).
\end{equation}
By De Giorgi's theorem (see, for instance, \cite[Theorem~8.13]{GM2012} and \cite[Corollary~8.12]{GM2012}), $Dw \in C^{0,\beta_{0}}(\smash{\overline{B}_{3\varrho/4}(x_{0}^{\prime})})$, where $\beta_{0}=\beta_{0}(L, N, \mu) \in (0,1)$. In particular,
\begin{equation}\label{eq DGestimate3898439}
[Dw]_{C^{0, \beta_{0}}(\smash{\overline{B}_{3\varrho/4}(x^{\prime}_{0})})} \leq C_{15} \varrho^{-\beta_{0}}\Bigl(\varrho^{1-N}\int_{B_{\varrho}(x^{\prime}_{0})}|Dw|^{2}\diff x^{\prime}\Bigr)^{1/2}\leq C_{16} \varrho^{-\beta_{0}},
\end{equation}
where the last estimate comes from \eqref{eq estonL2weightednormofdoubleu}. Define $A(x_{0}^{\prime}):=D^{2}a(Dw(x^{\prime}_{0}))$ and $A(x^{\prime}):=D^{2}a(Dw(x^{\prime}))$ for each $x^{\prime} \in \smash{\overline{B}_{3\varrho/4}}(x^{\prime}_{0})$. By \eqref{eq estonhessofa} and \eqref{eq DGestimate3898439},  $A(x^{\prime}) \in C^{0,\beta_{0}}(\smash{\overline{B}_{3\varrho/4}(x_{0}^{\prime})})$.  Next, we translate and rescale,  and then apply Schauder estimates (see, for instance, \cite[Theorem~5.19]{GM2012})  to obtain  
\begin{equation}\label{eq Schestimatesnopt}
\varrho\|D^{2}w\|_{C(\smash{\overline{B}_{\varrho/2}(x_{0}^{\prime})})} + \varrho^{1+\beta_{0}}[D^{2}w]_{C^{0,\beta_{0}}(\smash{\overline{B}_{\varrho/2}(x^{\prime}_{0})})} \leq C_{17} \Bigl( \varrho^{1-N}\int_{B_{\varrho}(x^{\prime}_{0})} |Dw|^{2}\diff x^{\prime} \Bigr)^{1/2}.
\end{equation}
In view of \eqref{eq estonL2weightednormofdoubleu} and \eqref{eq Schestimatesnopt}, 
\begin{equation}\label{eq sigma-H-contfor2u}
[Dw]_{C^{0, \sigma}(\smash{\overline{B}_{\varrho/2}(x^{\prime}_{0})})} \leq C_{18}\varrho^{-\sigma},
\end{equation}
where $C_{18}=C_{18}(C_{0}, L, M, N, \mu, \sigma, \|f\|_{L^{\infty}(\mathbb{R}^{N})}, \|Du\|_{C^{0,\sigma}(\smash{\overline{B}_{R_{0}}})})>0$. Then, by \eqref{eq estonhessofa} and \eqref{eq sigma-H-contfor2u}, for each $x^{\prime} \in \smash{\overline{B}_{\varrho/2}}(x^{\prime}_{0})$, 
\begin{equation}\label{eq oscillationofA}
\begin{split}
|A(x^{\prime})-A(x^{\prime}_{0})| &\leq L|Dw(x^{\prime})-Dw(x^{\prime}_{0})| \\
& \leq L[Dw]_{C^{0, \sigma}(\smash{\overline{B}_{\varrho/2}(x^{\prime}_{0})})}|x^{\prime}-x^{\prime}_{0}|^{\sigma}\\
& \leq C_{19}\varrho^{-\sigma}|x^{\prime}-x^{\prime}_{0}|^{\sigma}.
\end{split}
\end{equation}
Let $t \in (0, \varrho/2]$ and $\psi_{i} \in W^{1,2}(B_{t}(x^{\prime}_{0}))$ be a unique solution to the following homogeneous problem
\begin{equation}\label{eq homconstantcoeffsndorder}
\begin{cases}
\mathrm{div}(A(x_{0}^{\prime}) D\psi_{i})=0 \,\ \text{in}\,\ B_{t}(x^{\prime}_{0}),\\
\psi_{i}-w_{i} \in W^{1,2}_{0}(B_{t}(x^{\prime}_{0})).
\end{cases}
\end{equation}
By \cite[Proposition~5.8]{GM2012} (see also \cite[Chapter~III, Theorem~2.1]{giaquinta-book}), there exists $C_{20}=C_{20}(L, N, \mu)>0$ such that for each $r \in (0, t]$,
\begin{equation}\label{eq constcoeffreginitialgm58}
\int_{B_{r}(x_{0}^{\prime})}|D\psi_{i}|^{2} \diff x^{\prime} \leq C_{20} \Bigl(\frac{r}{t}\Bigr)^{N-1}  \int_{B_{t}(x^{\prime}_{0})}|D\psi_{i}|^{2}\diff x^{\prime}.
\end{equation}
Taking $\psi_{i}-w_{i}$, which is extended by zero on $B^{c}_{t}(x^{\prime}_{0})$, as a test function in both \eqref{eq homholdercoeffsndorder} and \eqref{eq homconstantcoeffsndorder}, using the ellipticity property of $A(x^{\prime}_{0})$ (see \eqref{eq ellipticityofagen}), the Cauchy-Schwarz inequality, \eqref{eq oscillationofA}, and Young's inequality, we obtain 
\begin{equation*}
\begin{split}
\mu \int_{B_{t}(x^{\prime}_{0})} |D\psi_{i}-Dw_{i}|^{2}\diff x^{\prime} &\leq \int_{B_{t}(x^{\prime}_{0})}\langle A(x^{\prime}_{0})(D\psi_{i}-Dw_{i}), D\psi_{i}-Dw_{i}\rangle \diff x^{\prime}\\
& = \int_{B_{t}(x^{\prime}_{0})}\langle (A(x^{\prime})-A(x^{\prime}_{0}))Dw_{i}, D\psi_{i}-Dw_{i}\rangle \diff x^{\prime}\\
& \leq \int_{B_{t}(x^{\prime}_{0})}|A(x^{\prime})-A(x^{\prime}_{0})| |Dw_{i}|  |D\psi_{i}-Dw_{i}| \diff x^{\prime} \\
& \leq C_{21} \Bigl(\frac{t}{\varrho}\Bigr)^{2\sigma}\int_{B_{t}(x^{\prime}_{0})}|Dw_{i}|^{2}\diff x^{\prime} + \frac{\mu}{2}\int_{B_{t}(x^{\prime}_{0})} |D\psi_{i}-Dw_{i}|^{2}\diff x^{\prime},
\end{split}
\end{equation*}
and hence
\begin{equation}\label{eq estL2distkornstrick}
\int_{B_{t}(x^{\prime}_{0})} |D\psi_{i}-Dw_{i}|^{2}\diff x^{\prime} \leq C_{22} \Bigl(\frac{t}{\varrho}\Bigr)^{2\sigma}\int_{B_{t}(x^{\prime}_{0})}|Dw_{i}|^{2}\diff x^{\prime}.
\end{equation}
By \eqref{eq constcoeffreginitialgm58}, \eqref{eq estL2distkornstrick} and by the inequality 
\begin{equation}\label{eq simple2inequality}
|z^{\prime}_{1}+z^{\prime}_{2}|^{2} \leq 2|z^{\prime}_{1}|^{2}+2|z^{\prime}_{2}|^{2}, 
\end{equation}
which is a consequence of Jensen's inequality, for each $r \in (0, t]$,
\begin{equation*}
\int_{B_{r}(x^{\prime}_{0})} |D^{2}w|^{2}\diff x^{\prime} \leq C_{23} \Bigl(\Bigl(\frac{r}{t}\Bigr)^{N-1}+\Bigl(\frac{t}{\varrho}\Bigr)^{2\sigma}\Bigr)\int_{B_{t}(x^{\prime}_{0})}|D^{2}w|^{2}\diff x^{\prime}.
\end{equation*}
This, together with the Poincar\'e and Caccioppoli inequalities, implies that, for each $r \in (0,t]$,
\begin{equation}\label{eq 12eqestimL2fromfreezing}
\int_{B_{r}(x^{\prime}_{0})} |Dw-(Dw)_{B_{r}(x^{\prime}_{0})}|^{2}\diff x^{\prime} \leq C_{24} \Bigl(\frac{r}{2t}\Bigr)^{2}  \Bigl(\Bigl(\frac{r}{2t}\Bigr)^{N-1}+\Bigl(\frac{2t}{\varrho}\Bigr)^{2\sigma}\Bigr)\int_{B_{2t}(x^{\prime}_{0})}|Dw-(Dw)_{B_{2t}(x^{\prime}_{0})}|^{2}\diff x^{\prime}.
\end{equation}
If $r \in (t, 2t]$, then \eqref{eq 12eqestimL2fromfreezing}, with $C_{24}$ replaced by $C_{25}$, clearly holds (see \eqref{eq variance min} and \eqref{eq monotonicity variance}). The estimate  \eqref{eq initialdecayduetoGGplusgainfromf} then follows from \eqref{eq variance min}, \eqref{eq simple2inequality}, \eqref{eq 12eqestimL2fromfreezing}, and \eqref{eq 7591estonL2dist}.
This completes our proof of Proposition~\ref{lemma propregofv}. 
\end{proof}

In both cases, the desired decay estimates for a solution to the comparison problem, follow immediately from Proposition~\ref{lemma propregofv}~\ref{cap constraints and decay} once the initial estimate on the Lagrange multiplier provided by Proposition~\ref{lemma propregofv}~\ref{1st item initial reg for v} is improved. The next two subsections are devoted to establishing this improvement.
\subsection{Estimates on the Lagrange multiplier in the case $h(x, \nu)=g(x)\Phi(\nu)$}
The next lemma improves Proposition~\ref{lemma propregofv}~\ref{1st item initial reg for v} provided that we have a suitable estimate on the $L^{2}$ distance between $u$ and $v$. Let $R_{*} \in (0,R_{0}]$ be given by Proposition~\ref{lemma propregofv}~\ref{cap constraints and decay} applied with $a=a_{K, \Phi}$. We shall assume that $R \in (0, R_{*}]$. 
\begin{lemma}\label {lemma improvedlambda}
Let $v$ be a solution to \eqref{eq Dirichletproblemforsolofcomp} and $\sigma \in (0,1)$ be given by \eqref{eq regularityexponentsigma}. Assume that
\begin{equation}\label{eq rik40093429r0k302k}
\int_{B_{R}}|Du-Dv|^{2} \diff x^{\prime} \leq C^{\prime} R^{N-1}\omega^{2k}(R)
\end{equation} 
for some $C^{\prime}>0$ and $k \in \mathbb{N}\setminus \{0\}$. Then there exists $C=C(C^{\prime}, L, M, N, [Du]_{C^{0, \sigma}(\smash{\overline{B}_{R_{0}}})})>0$ such that
\[
|\lambda| \leq C R^{-1}\omega^{k}(R) +  C R^{\sigma-1}. 
\] 
\end{lemma}
\begin{proof} Let $\eta \in C^{\infty}_{c}(\mathbb{R}^{N-1})$ be such that $\eta=1$ on $B_{R/2}$, $\eta=0$ on $B_{R}^{c}$ and $|D\eta| \leq 4/R$. Recall that, by virtue of Proposition~\ref{lemma propregofv}~\ref{cap constraints and decay} applied with $a=a_{K, \Phi}$ and Remark~\ref{rem uniformL2estimproduct},  $(x^{\prime}, v(x^{\prime})) \in \mathscr{C}_{T}$ for each $x^{\prime} \in B_{R}$ (see \eqref{eq cylinder C_T}).  In view of  \eqref{eq 01estonhtau} and \eqref{eq Euler-Lagrange for comp}, 
\[
|\lambda| \leq C_{1}  R^{1-N}\left| \lambda\int_{B_{R}}f(x^{\prime}, v) \eta \diff x^{\prime}\right| = C_{1} R^{1-N}\left| \int_{B_{R}} \langle Da_{K, \Phi}(Dv), D\eta \rangle \diff x^{\prime}\right|,
\]
where $C_{1}=C_{1}(M,N)>0$. Since $\eta =0$ on $\partial B_{R}$, integrating by parts, we observe that $\int_{B_{R}}\langle \xi, D\eta\rangle  \diff x^{\prime} =0$ for each $\xi \in \mathbb{R}^{N-1}$. In particular, choosing $\xi = Da_{K, \Phi}((Du)_{B_{R}})$, we have that
\begin{align*}
|\lambda| R^{N} &\leq C_{1} R\left|\int_{B_{R}}\langle Da_{K, \Phi}(Dv)-Da_{K, \Phi}((Du)_{B_{R}}), D\eta \rangle \diff x^{\prime} \right| \\
& \leq C_{2} \int_{B_{R}}|Da_{K, \Phi}(Dv)-Da_{K, \Phi}((Du)_{B_{R}})| \diff x^{\prime} \\
& \leq C_{3} \int_{B_{R}}|Dv-Du| \diff x^{\prime} +C_{3}\int_{B_{R}}|Du-(Du)_{B_{R}}| \diff x^{\prime},
\end{align*}
where we have used \eqref{eq estonhessproduct} and the triangle inequality. Applying Jensen's inequality and using \eqref{eq rik40093429r0k302k}, we deduce the estimate
\[
\int_{B_{R}}|Dv-Du| \diff x^{\prime}  \leq C_{4} R^{N-1}\omega^{k}(R).
\]
Next, recalling that $u \in C^{1,\sigma}(\smash{\overline{B}_{R_{0}}})$ and relying on Campanato's characterization of H\"older continuity (see \cite{Campanato}*{Teorema I.2}, \cite[Chapter~III, Theorem~1.2]{giaquinta-book}, \cite[Theorem~5.5]{GM2012}), we have
\[
\int_{B_{R}}|Du-(Du)_{B_{R}}| \diff x^{\prime} \leq C_{5} R^{N-1+\sigma}.
\]
Combining the last three estimates completes the proof of Lemma~\ref{lemma improvedlambda}. 
\end{proof}
The next result is complementary to the previous lemma. 
\begin{lemma} \label{lemma complementary estimate}
Let $v$ be a solution to \eqref{eq Dirichletproblemforsolofcomp} and $\sigma \in (0,1)$ be given by \eqref{eq regularityexponentsigma}. Assume that there exist constants $\Upsilon>0$ and $k \in \mathbb{N}$ such that
\[
|\lambda| \leq \Upsilon R^{-1}\omega^{k}(R).
\]
Then there exists $C=C(K, L, \Lambda, M, N, \alpha, \mu, \sigma, \|f\|_{L^{\infty}(\mathbb{R}^{N})}, [g]_{C^{0,\alpha}(\mathbb{R}^{N})}, \|Du\|_{C^{0,\sigma}(\smash{\overline{B}_{R_{0}}})})>0$ such that 
\[
\int_{B_{R}}|Du-Dv|^{2} \diff x^{\prime} \leq C R^{N-1+\frac{2\alpha}{2-\alpha}} + C  \Upsilon^{2} R^{N-1} \omega^{2(k+1)}(R).
\]
\end{lemma}
\begin{proof}
In view of \eqref{eq convexitypropak} and \eqref{eq Dirichletproblemforsolofcomp}, we have
\begin{equation}\label{eq i54it90i4509i0op2kof2ok}
\frac{\mu}{2}\int_{B_{R}}|Du-Dv|^{2}\diff x^{\prime} \leq \int_{B_{R}}(a_{K, \Phi}(Du)-a_{K,\Phi}(Dv))\diff x^{\prime} + \lambda \int_{B_{R}}f(x^{\prime}, v)(u-v) \diff x^{\prime}=:I_{1}+I_{2}.
\end{equation}
Using \eqref{eq 01estonhtau} and the facts that $a_{K, \Phi}=a_{\Phi}$ on $B_{K}$, $\|Du\|_{C(\smash{\overline{B}_{R}})} \leq K$ and $a_{\Phi} \leq a_{K, \Phi}$, we deduce the following chain of estimates
\begin{equation*}
\begin{split}
\frac{I_{1}}{M} &\leq g(0^{\prime}, u(0^{\prime})) \int_{B_{R}}(a_{\Phi}(Du)-a_{\Phi}(Dv)) \diff x^{\prime} \\
&\leq \int_{B_{R}}(g(0^{\prime}, u(0^{\prime})) - g(x^{\prime}, u(x^{\prime}))) (a_{\Phi}(Du)-a_{\Phi}(Dv)) \diff x^{\prime} \\
& \qquad + \int_{B_{R}} g(x^{\prime}, u(x^{\prime})) a_{\Phi}(Du) \diff x^{\prime}  - \int_{B_{R}}g(x^{\prime}, v(x^{\prime})) a_{\Phi}(Dv) \diff x^{\prime} \\ 
& \qquad \qquad  + \int_{B_{R}}(g(x^{\prime}, v(x^{\prime})) - g(x^{\prime}, u(x^{\prime}))) a_{\Phi}(Dv) \diff x^{\prime}.\\
\end{split}
\end{equation*}
By Proposition~\ref{lemma propregofv}~\ref{cap constraints and decay} applied with $a=a_{K, \Phi}$ (see \eqref{eq cap constraints for v}) and Remark~\ref{rem uniformL2estimproduct}, $v \in \mathscr{A}_{T}$ (see  \eqref{eq admclisoplocal}). Given that $u$ is a minimizer of the isoperimetric problem defined by \eqref{eq defofisoper1}, \eqref{eq defofisoper2} and $v$ is a competitor for this problem, we observe that the difference between the second and third integrals on the right-hand side of the last inequality is nonpositive. Using this, together with \eqref{eq 01estonhtau} and the facts that $g \in C^{0,\alpha}(\mathbb{R}^{N})$,  $a_{\Phi}$ is Lipschitz on $\mathbb{R}^{N-1}$ with a Lipschitz constant $\Lambda>0$ (recall that $a_{\Phi}(x^{\prime})=\Phi(-x^{\prime},1)$  and see the assertions \ref{assert 1},~\ref{assert 3} of Definition~\ref{def of uniformly elliptic integrand}),  we deduce the following
\begin{equation*}
\begin{split}
\frac{I_{1}}{M} &\leq [g]_{C^{0,\alpha}(\mathbb{R}^{N})}\Lambda (1+K^{\alpha})\int_{B_{R}}|x^{\prime}|^{\alpha}|Du-Dv|\diff x^{\prime} + [g]_{C^{0,\alpha}(\mathbb{R}^{N})} \int_{B_{R}}|u-v|^{\alpha} a_{\Phi}(Dv) \diff x^{\prime}\\
& \leq C_{1}\int_{B_{R}}|x^{\prime}|^{2\alpha}\diff x^{\prime} + \varepsilon \int_{B_{R}}(|Du-Dv|^{2}+R^{-2}|u-v|^{2})\diff x^{\prime} +C_{1}R^{\frac{2\alpha}{2-\alpha}}\int_{B_{R}}a_{\Phi}(Dv)^{\frac{2}{2-\alpha}}\diff x^{\prime}\\
&  \leq C_{1}\int_{B_{R}}|x^{\prime}|^{2\alpha}\diff x^{\prime} + \varepsilon C_{2} \int_{B_{R}}|Du-Dv|^{2}\diff x^{\prime} +C_{1}R^{\frac{2\alpha}{2-\alpha}}\int_{B_{R}}a_{\Phi}(Dv)^{\frac{2}{2-\alpha}}\diff x^{\prime},
\end{split}
\end{equation*} 
where we have also used the Young  and Poincaré inequalities. In the last inequality $\varepsilon>0$ is a constant that will be fixed later for the proof to work; $C_{1}$ is a positive constant that depend only on $K, \Lambda, \alpha, \varepsilon,  [g]_{C^{0,\alpha}(\mathbb{R}^{N})}$; $C_{2}$ is a positive constant depending only on $N$. In view of the assertions \ref{assert 1},~\ref{assert 3} of Definition~\ref{def of uniformly elliptic integrand},
\[
\int_{B_{R}}a_{\Phi}(Dv)^{\frac{2}{2-\alpha}} \diff x^{\prime}= \int_{B_{R}}\Phi(-Dv,1)^{\frac{2}{2-\alpha}} \diff x^{\prime} \le \Lambda^{\frac{2}{2-\alpha}} \int_{B_{R}} (1+|Dv|^{2})^{\frac{1}{2-\alpha}}  \diff x^{\prime} \leq C_{3} R^{N-1},
\]
where the last estimate comes from Young's inequality and Remark~\ref{rem uniformL2estimproduct}. Thus,  
\begin{equation}\label{eq-I_1}
\frac{I_{1}}{M} \leq C_{4}R^{N-1+\frac{2\alpha}{2-\alpha}} + \varepsilon C_{2} \int_{B_{R}}|Du-Dv|^{2}\diff x^{\prime},
\end{equation}
where $C_{4}=C_{4}(K, \Lambda, N, \alpha, \varepsilon, [g]_{C^{0, \alpha}(\mathbb{R}^{N})})>0$. Next, we estimate $I_{2}$. Using the assumption $|\lambda| \leq \Upsilon R^{-1}\omega^{k}(R)$ and the fact that $u$ and $v$ satisfy the same volume constraint, we have
\begin{equation}\label{est-I2-fist}
\begin{split}
I_{2} &\leq |\lambda| \left|\int_{B_{R}}\int_{0}^{u(x^{\prime})}f(x^{\prime}, v) \diff t\diff x^{\prime} - \int_{B_{R}}\int_{0}^{v(x^{\prime})} f(x^{\prime}, v) \diff t \diff x^{\prime}\right|\\
& \leq \Upsilon R^{-1}\omega^{k}(R) \left|\int_{B_{R}}\int_{0}^{u(x^{\prime})}(f(x^{\prime}, v)-f(x^{\prime}, t)) \diff t\diff x^{\prime} - \int_{B_{R}}\int_{0}^{v(x^{\prime})} (f(x^{\prime}, v)-f(x^{\prime}, t)) \diff t \diff x^{\prime}\right|\\
& = \Upsilon R^{-1}\omega^{k}(R)\left|\int_{B_{R}}\int_{0}^{u(x^{\prime})-v(x^{\prime})}(f(x^{\prime}, v)-f(x^{\prime}, t+v))\diff t \diff x^{\prime} \right|.
\end{split}
\end{equation}
Since $u=v$ on $\partial B_{R}$, applying Proposition~\ref{lemma propregofv}~\ref{2item initial reg for v} (in particular, \eqref{eq regularityestimforvcomp}) with $a=a_{K, \Phi}$, together with Remark~\ref{rem uniformL2estimproduct}, yields
\begin{equation}\label{eq linftyestimationondiffuminusv}
\|u-v\|_{C(\smash{\overline{B}_{R}})} \leq \|Du-Dv\|_{C(\smash{\overline{B}_{R}})} R \leq C_{5}R.
\end{equation}
Since $\omega: [0, \diam(\mathscr{C}_{T})] \to [0,1]$ is nondecreasing and subadditive (see \eqref{eq minmodulusofcontinuityoff}), \eqref{eq linftyestimationondiffuminusv} implies that for each $x^{\prime} \in B_{R}$,
\begin{equation}\label{eq estonomegaofdistuv}
\omega(|u(x^{\prime})-v(x^{\prime})|) \leq \omega(C_{5}R) \leq C_{6}\omega (R).
\end{equation}
In \eqref{eq estonomegaofdistuv}, we have used that $R_{*}$ is small enough with respect to $T$ so that $C_{6}R \leq \diam(\mathscr{C}_{T})$. Using \eqref{est-I2-fist} and \eqref{eq estonomegaofdistuv}, we have
\begin{equation}\label{eq estoni2bound}
\begin{split}
I_{2} & \leq \Upsilon R^{-1} \omega^{k}(R)\int_{B_{R}}|u-v| \omega(|u-v|) \diff x^{\prime} \leq   \varepsilon \int_{B_{R}}R^{-2}|u-v|^{2}\diff x^{\prime}+ C_{7} \Upsilon^{2} \int_{B_{R}}\omega^{2(k+1)}(R) \diff x^{\prime}\\
& \leq \varepsilon C_{2}\int_{B_{R}}|Du-Dv|^{2} \diff x^{\prime} + C_{8} \Upsilon^{2} R^{N-1}\omega^{2(k+1)}(R),
\end{split}
\end{equation}
where $C_{8}=C_{8}(K, L, \Lambda, M, N, \varepsilon, \mu, \sigma, \|f\|_{L^{\infty}(\mathbb{R}^{N})}, \|Du\|_{C^{0,\sigma}(\smash{\overline{B}_{R_{0}}})})>0$ and we have used the Young and Poincaré inequalities. Choosing $\varepsilon>0$ sufficiently small, depending only on $M$, $N$ and $\mu$, recalling \eqref{eq i54it90i4509i0op2kof2ok} and gathering together \eqref{eq-I_1} and \eqref{eq estoni2bound}, we deduce that
\[
\int_{B_{R}}|Du-Dv|^{2}\diff x^{\prime} \leq C_{9} R^{N-1+\frac{2\alpha}{2-\alpha}} + C_{9} \Upsilon^{2} R^{N-1}\omega^{2(k+1)}(R),
\]
where $C_{9}=C_{9}(K, L, \Lambda, M, N, \alpha, \mu, \sigma, \|f\|_{L^{\infty}(\mathbb{R}^{N})}, [g]_{C^{0,\alpha}(\mathbb{R}^{N})}, \|Du\|_{C^{0,\sigma}(\smash{\overline{B}_{R_{0}}})})>0$. This completes our proof of Lemma~\ref{lemma complementary estimate}.
\end{proof}

 By iterating the bounds established in the preceding lemmas, we deduce the following refined estimates.

\begin{cor}\label{cor improvedestonlambda}
There exists $C=C(K, L, \Lambda, M, N, \alpha, \mu, \sigma, \|f\|_{L^{\infty}(\mathbb{R}^{N})}, [g]_{C^{0,\alpha}(\mathbb{R}^{N})}, \|Du\|_{C^{0,\sigma}(\smash{\overline{B}_{R_{0}}})})>0$ such that
\[
|\lambda| \leq C R^{\sigma-1}
\]
and
\[
\int_{B_{R}}|Du-Dv|^{2} \diff x^{\prime} \leq C R^{N-1+\frac{2\alpha}{2-\alpha}} + C R^{N-1+2\sigma}\omega^{2}(R).
\]
\end{cor}
\begin{proof}[Proof of Corollary~\ref{cor improvedestonlambda}]
Applying Proposition~\ref{lemma propregofv}~\ref{1st item initial reg for v} with $a=a_{K, \Phi}$, together with Remark~\ref{rem uniformL2estimproduct}, we have $|\lambda|  \leq C_{1} R^{-1}$, where $C_{1}=C_{1}(K, L, \Lambda, M,N)>0$. By Lemma~\ref{lemma complementary estimate} with $\Upsilon=C_{1}$ and $k=0$, one has
\[
\int_{B_{R}}|Du-Dv|^{2} \diff x^{\prime} \leq C_{2} R^{N-1+\frac{2\alpha}{2-\alpha}} + C_{2} R^{N-1}\omega^{2}(R). 
\]
Since $R \in (0,1)$ and $\sigma \leq \frac{\alpha}{2(2-\alpha)}$ (see \eqref{eq regularityexponentsigma}), $R^{\frac{\alpha}{2-\alpha}} \leq R^{2\sigma}$. Without loss of generality, we assume that $R^{\frac{\alpha}{2-\alpha}} \leq \omega(R)$. Then 
\[
\int_{B_{R}}|Du-Dv|^{2} \diff x^{\prime} \leq C_{3} R^{N-1}\omega^{2}(R),
\]
which, in view of Lemma~\ref{lemma improvedlambda} applied with $C^{\prime}=C_{3}$ and $k=1$, yields the estimate
\[
|\lambda| \leq C_{4} R^{-1} \omega(R)+ C_{4} R^{\sigma-1}.
\]
If $\omega(R)\leq R^{\sigma}$, then $|\lambda| \leq C_{5} R^{\sigma-1}$, and applying Lemma~\ref{lemma complementary estimate} with $\Upsilon=C_{5}R^{\sigma}$ and $k=0$ completes our proof. Otherwise, $|\lambda| \leq C_{5} R^{-1} \omega(R)$. Then, applying Lemma~\ref{lemma complementary estimate} with $\Upsilon=C_{5}$ and $k=1$, we obtain 
\[
\int_{B_{R}}|Du-Dv|^{2} \diff x^{\prime} \leq C_{6}R^{N-1+\frac{2\alpha}{2-\alpha}}+ C_{6} R^{N-1}\omega^{4}(R) \leq C_{7} R^{N-1}\omega^{4}(R),
\]
since $R^{\frac{2\alpha}{2-\alpha}} \leq R^{4\sigma} < \omega^{4}(R)$. If $\omega^{2}(R)\leq R^{\sigma}$, then, by Lemma~\ref{lemma improvedlambda} applied with $C^{\prime}=C_{7}$ and $k=2$, $|\lambda| \leq C_{8} R^{\sigma-1}$. Thus, applying Lemma~\ref{lemma complementary estimate} with $\Upsilon=C_{8}R^{\sigma}$ and $k=0$ completes our proof. Otherwise, there exists $k \in \mathbb{N}\setminus\{0,1, 2\}$ such that $R^{\sigma}<\omega^{k-1}(R)$ and $\omega^{k}(R) \leq R^{\sigma}$. Indeed, choosing $R_{0}>0$ small enough and taking into account that $\omega(t) \to 0$ as $t \to 0^{+}$, we can always ensure that if $R \leq R_{0}$, then $\omega(R)\leq 1/2$. 

Altogether, at the iteration corresponding to $k-1$, we shall obtain that
\[
\int_{B_{R}}|Du-Dv|^{2} \diff x^{\prime} \leq C_{*}R^{N-1+\frac{2\alpha}{2-\alpha}}+ C_{*}R^{N-1}\omega^{2k}(R)\leq 2C_{*}R^{N-1}\omega^{2k}(R),
\]
since $\omega^{2k}(R) > R^{\frac{2k}{k-1}\sigma} > R^{4\sigma}\geq R^{\frac{2\alpha}{2-\alpha}}$.
 Applying Lemma~\ref{lemma improvedlambda} with $C^{\prime}= 2C_{*}$ then yields the estimate 
 \[|\lambda| \leq \widetilde{C} R^{-1} \omega^{k}(R) +\widetilde{C} R^{\sigma-1} \leq 2\widetilde{C} R^{\sigma-1}.\] By Lemma~\ref{lemma complementary estimate} applied with $\Upsilon=2\widetilde{C}R^{\sigma}$ and $k=0$, \[\int_{B_{R}}|Du -Dv|^{2} \diff x^{\prime} \leq C R^{N-1+\frac{2\alpha}{2-\alpha}} +C R^{N-1+2\sigma}\omega^{2}(R).\]  
This completes our proof of Corollary~\ref{cor improvedestonlambda}.
\end{proof}
\subsection{Estimates on the Lagrange multiplier in the case $h(x, \nu)=\langle A(x) \nu, \nu\rangle^{1/2}$} 
We now establish the analogue of Lemma~\ref{lemma complementary estimate} in the present setting. Let $R_{*} \in (0,R_{0}]$ be given by Proposition~\ref{lemma propregofv}~\ref{cap constraints and decay} applied with $a=a_{K, A}$. We assume that $R \in (0, R_{*}]$. 
\begin{lemma}\label{lemma complementary estimate2}
Let $a_{K,A}$ be given by \eqref{eq defn of akproduct-A}, $v$ be a solution to \eqref{eq generalDirichletproblem} with $a=a_{K, A}$ and $\sigma \in (0,1)$ be given by \eqref{sigma-for-A}. Assume that there exist constants $\Upsilon>0$ and $k \in \mathbb{N}$ such that
\[
|\lambda| \leq \Upsilon R^{-1}\omega^{k}(R).
\]
Then there exists $C=C(K, L, \Lambda_{A}, M, N, \alpha, \mu, \sigma, [A]_{C^{0,\alpha}(\mathbb{R}^{N})}, \|f\|_{L^{\infty}(\mathbb{R}^{N})}, \|Du\|_{C^{0,\sigma}(\smash{\overline{B}_{R_{0}}})})>0$ such that 
\[
\int_{B_{R}}|Du-Dv|^{2} \diff x^{\prime} \leq C R^{N-1+\frac{2\alpha}{2-\alpha}} + C  \Upsilon^{2} R^{N-1} \omega^{2(k+1)}(R).
\]
\end{lemma}
\begin{proof}
Applying \eqref{eq weaksoltoDirichletgeneral} and \eqref{eq ellipticityofagen}  with $a=a_{K,A}$ (see \eqref{eq convexitypropak} with $a_{K, \Phi}$ replaced by $a_{K, A}$), we get 
\begin{equation}\label{fist-anisopA}
\frac{\mu}{2}\int_{B_{R}}|Du-Dv|^{2}\diff x^{\prime} \leq \int_{B_{R}}(a_{K, A}(Du)-a_{K,A}(Dv))\diff x^{\prime} + \lambda \int_{B_{R}}f(x^{\prime}, v)(u-v) \diff x^{\prime}=:I_{1}+I_{2}.
\end{equation}
Let $\varepsilon>0$. We shall fix it later for the proof to work. Since $I_2$ involves just the density $f$ and the Lagrange multiplier, it has been already estimated in \eqref{eq estoni2bound} by
\begin{equation}\label{f}
I_2 \leq  \varepsilon C_{1} \int_{B_R} |Du-Dv|^2\,dx' + C_{2} \Upsilon^{2} R^{N-1}\omega^{2(k+1)}(R), 
\end{equation}
where $C_{1}=C_{1}(N)>0$ and $C_{2}=C_{2}(K, L, \Lambda_{A}, M, N, \varepsilon, \mu, \sigma, \|f\|_{L^{\infty}(\mathbb{R}^{N})}, \|Du\|_{C^{0,\sigma}(\smash{\overline{B}_{R_{0}}})})>0$.
It remains to estimate $I_1$. For the sake of readability, we set the following notations
\begin{equation}\label{notationsA}
\begin{split}
    A_{u(0^{\prime})}:=A(0^{\prime},u(0^{\prime})), & \quad  A_{u(x')}:=A(x',u(x')), \quad A_{v(x^{\prime})}:=A(x^{\prime}, v(x^{\prime})), \\ 
    & \eta:=(-Du(x'),1), \quad \zeta:=(-Dv(x'),1).
    \end{split}
\end{equation}
Using \eqref{eq 01estonhtau}, the facts that $a_{K, A}=a_{A}$ on $B_{K}$, $\|Du\|_{C(\smash{\overline{B}_{R}})} \leq K$ and $a_{A} \leq a_{K, A}$, we deduce 
\begin{equation}\label{main-aniso-A}
\begin{split}
{I_{1}}& \leq\int_{B_R} a_A(Du)-a_A(Dv)\, \diff x^\prime=\int_{B_{R}} \langle A_{u(0^{\prime})}\eta, \eta \rangle^{1/2}-\langle A_{u(0^{\prime})} \zeta, \zeta \rangle^{1/2} \diff x^{\prime} \\
&= \int_{B_{R}} \langle A_{u(0^{\prime})} \eta, \eta \rangle^{1/2}-\langle A_{u(x')} \eta, \eta \rangle^{1/2} \diff x^{\prime} + \int_{B_{R}} \langle A_{u(x')} \zeta, \zeta \rangle^{1/2} -\langle A_{u(0^{\prime})}\zeta, \zeta \rangle^{1/2} \diff x^{\prime}\\
& \qquad + \int_{B_{R}} \langle A_{u(x')} \eta, \eta \rangle^{1/2}-\langle A_{v(x')} \zeta, \zeta \rangle^{1/2} \diff x^{\prime} +\int_{B_{R}} \langle A_{v(x')} \zeta, \zeta \rangle^{1/2}-\langle A_{u(x')} \zeta, \zeta\rangle^{1/2} \diff x^{\prime} \\
&=:I'_{1}+I'_{2}+I'_{3}+I'_{4}.
\end{split}
\end{equation}
By Proposition~\ref{lemma propregofv}~\ref{cap constraints and decay} applied with $a=a_{K, A}$ (see \eqref{eq cap constraints for v}) and \eqref{eq estimondirevermatrix}, $v \in \mathscr{A}_{T}$ (see \eqref{eq admclisoplocal}). Since $u$ is a minimizer of \eqref{eq anperfunctmatrixA} under \eqref{eq isoperconstrcomp-A} and $v$ is a competitor, we observe that $I'_3\leq 0$. Next, we estimate $I'_1+I'_2$. Define $\gamma(t):=\zeta+t(\eta-\zeta)$ for $t \in[0,1]$. Then we obtain
\begin{equation}\label{estI1+I2}
\begin{aligned}
    &\langle A_{u(0^{\prime})} \eta,\eta\rangle^{1 / 2}-\langle A_{u(x')} \eta, \eta \rangle^{1 / 2}-(\langle A_{u(0^{\prime})} \zeta, \zeta\rangle^{1 / 2}-\langle A_{u(x')} \zeta, \zeta\rangle^{1 / 2})\\
    &\qquad =\int_0^1{ \frac{d}{d t}(\langle A_{u(0^{\prime})} \gamma(t), \gamma(t)\rangle^{1 / 2}-\langle A_{u(x')} \gamma(t), \gamma(t)\rangle^{1 / 2}) }\,d t\\
    &\qquad =\int_0^1 {\frac{\langle A_{u(0^{\prime})} \gamma(t), \eta-\zeta\rangle}{\langle A_{u(0^{\prime})} \gamma(t), \gamma(t)\rangle^{1 / 2}}-\frac{\langle A_{u(x')} \gamma(t), \eta-\zeta\rangle}{\langle A_{u(x')} \gamma(t), \gamma(t)\rangle^{1 / 2}}} \,d t\\
    &\qquad =\int_0^1 {\frac{\langle (A_{u(0^{\prime})}-A_{u(x')})  \gamma(t), \eta-\zeta\rangle}{\langle A_{u(0^{\prime})} \gamma(t), \gamma(t)\rangle^{1 / 2}}}\, dt+\int_0^1{\frac{\langle A_{u(x')} \gamma(t), \eta-\zeta\rangle}{\langle A_{u(0^{\prime})} \gamma(t), \gamma(t)\rangle^{1 / 2}}-\frac{\langle A_{u(x')} \gamma(t), \eta-\zeta\rangle}{\langle A_{u(x')} \gamma(t), \gamma(t)\rangle^{1 / 2}}} \,d t\\
    &\qquad=:J_1+J_2.
\end{aligned}
\end{equation}
Define $p:=\langle A_{u(0^{\prime})} \gamma (t), \gamma(t)\rangle$ and $q:=\langle A_{u(x')} \gamma(t),\gamma(t)\rangle$. Observe that 
\begin{equation}\label{eq squarerootestimates}
\Bigl|\frac{1}{p^{1/2}}-\frac{1}{q^{1/2}}\Bigr|=\frac{|p^{1/2}-q^{1/2}|}{p^{1/2}q^{1/2}}=\frac{|p-q|}{p^{1/2}q^{1/2}(p^{1/2}+q^{1/2})}.
\end{equation}
Now, using \eqref{uniform-ell}, \eqref{estI1+I2}, \eqref{eq squarerootestimates} and the Cauchy-Schwarz inequality, we find
\begin{equation}\label{estJ1}
    J_1\leq \int_0^1 {\frac{|\langle (A_{u(0^{\prime})}-A_{u(x')}) \gamma(t), \eta-\zeta\rangle|}{\langle A_{u(0^{\prime})} \gamma(t), \gamma(t)\rangle^{1 / 2}}}\,dt\leq \Lambda_A^{1/2}|A_{u(0^{\prime})}-A_{u(x')}|\,|\eta-\zeta|
\end{equation}
and
\begin{equation}\label{estJ2}
\begin{split}
    J_2
&\leq \int_0^1
\frac{|\langle A_{u(x')} \gamma(t),\eta-\zeta\rangle|
|\langle (A_{u(0^{\prime})}-A_{u(x')})\gamma(t),\gamma(t)\rangle|
}{
\langle A_{u(0^{\prime})} \gamma(t),\gamma(t)\rangle^{1/2}
\langle A_{u(x')} \gamma(t),\gamma(t)\rangle^{1/2}
(
\langle A_{u(0^{\prime})} \gamma(t),\gamma(t)\rangle^{1/2}
+
\langle A_{u(x')} \gamma(t),\gamma(t)\rangle^{1/2}
)
}\, dt\\
&\leq
\frac{1}{2}\Lambda_{A}^{3/2}|A_{u(x')}|\,|\eta-\zeta|
|A_{u(0^{\prime})}-A_{u(x')}|\\
&\leq 
\frac{N}{2}\Lambda_A^{5/2}
\,
|A_{u(0^{\prime})}-A_{u(x')}|
\,
|\eta-\zeta|,
\end{split}
\end{equation}
where we have used that $|A_{u(x')}|=\sqrt{\tr(\smash{A^{2}_{u(x')}})}\leq \tr(A_{u(x')})\leq N \Lambda_{A}$ (see \eqref{uniform-ell}). So putting together \eqref{estI1+I2}, \eqref{estJ1} and \eqref{estJ2}, and recalling \eqref{notationsA}, we obtain
\begin{equation}\label{estI1+I2-bis}
\begin{split}
    I'_1+I'_2 &\leq \int_{B_R}\,{\Bigl(\Lambda_{A}^{1/2}+\frac{N}{2}\Lambda_A^{2}\Bigr)
\,
|A_{u(0^{\prime})}-A_{u(x')}|
\,
|\eta-\zeta|}\, \diff x'\\
&=C_3\int_{B_R}\,{|A(0^{\prime}, u(0^{\prime}))-A(x',u(x'))| \, |(-Du(x'),1)-(-Dv(x'),1)|}\, \diff x'\\
&\leq C_3[A]_{C^{\alpha}(\mathbb{R}^{N})}\left( 1+K^\alpha \right)\int_{B_R}\, |x'|^\alpha\, |Du-Dv|\, \diff x'\\
& \leq C_{4}\int_{B_{R}}|x^{\prime}|^{2\alpha}\diff x^{\prime} + \varepsilon \int_{B_{R}}|Du-Dv|^{2} \diff x^{\prime},
\end{split}
\end{equation}
where $C_4=C_4(K, \Lambda_A, N,  \alpha, \varepsilon, [A]_{C^{0,\alpha}(\mathbb{R}^{N})})>0$ and the last estimate comes from Young's inequality.

Next, let us consider the term $I'_4$ in \eqref{main-aniso-A}. Using the assumptions \eqref{uniform-ell}, \eqref{Holder norm ineq}, the Cauchy-Schwarz inequality and \eqref{notationsA}, one has
\begin{equation*}
\begin{split}
    I_4'&=\int_{B_{R}} \langle A_{v(x')} \zeta, \zeta \rangle^{1/2}-\langle A_{u(x')} \zeta, \zeta \rangle^{1/2} \diff x^{\prime}\\
    &\leq \int_{B_R}\frac{| \langle A_{v(x')} \zeta, \zeta \rangle-\langle A_{u(x')}\zeta, \zeta \rangle|}{\langle A_{v(x')}\zeta, \zeta \rangle^{1/2}+\langle A_{u(x')}\zeta, \zeta \rangle^{1/2}} \diff x'\\
    &\leq \Lambda_{A}^{1/2}\int_{B_R}\frac{| \langle (A_{v(x')}-A_{u(x')}) \zeta, \zeta \rangle |}{2|\zeta|} \, \diff x'\\
    &\leq [A]_{C^{\alpha}(\mathbb{R}^{N})}\Lambda_{A}^{1/2}\int_{B_R}\, |u(x')-v(x')|^\alpha \,| \zeta| \, dx' \\
   &= [A]_{C^{\alpha}(\mathbb{R}^{N})}\Lambda_{A}^{1/2}\int_{B_R}\, |u(x')-v(x')|^\alpha \sqrt{1+|Dv|^{2}}\, dx'\\
    & \leq \varepsilon\int_{B_{R}}R^{-2}|u-v|^{2} \diff x^{\prime}+C_{5}R^{\frac{2\alpha}{2-\alpha}}\int_{B_{R}}(1+|Dv|^{2})^{\frac{1}{2-\alpha}}\diff x^{\prime}\\
    & \leq \varepsilon\int_{B_{R}}R^{-2}|u-v|^{2} \diff x^{\prime}+C_{6}R^{N-1+\frac{2\alpha}{2-\alpha}}+C_{7}R^{\frac{2\alpha}{2-\alpha}}\int_{B_{R}}|Dv|^{2}\diff x^{\prime}\\
    &\leq \varepsilon C_{1}\int_{B_{R}}|Du-Dv|^{2} \diff x^{\prime}+C_{8}R^{N-1+\frac{2\alpha}{2-\alpha}},
    \end{split}
    \end{equation*}
where we have also used the Young and Poincaré inequalities, and \eqref{eq estimondirevermatrix}. Using this, together with \eqref{main-aniso-A} and  \eqref{estI1+I2-bis}, we infer
\begin{equation}\label{eq 01stintegralbound}
I_{1} \leq  \varepsilon C_{9} \int_{B_{R}}|Du-Dv|^{2}\diff x^{\prime} + C_{10} R^{N-1+\frac{2\alpha}{2-\alpha}},
\end{equation} 
where $C_{9}=C_{9}(N)>0$ and $C_{10}=C_{10}(K, \Lambda_{A}, N, \alpha, \varepsilon, [A]_{C^{0,\alpha}(\mathbb{R}^{N})})>0$. 
Combining the estimates \eqref{eq 01stintegralbound} for $I_1$ and \eqref{f} for $I_{2}$ with \eqref{fist-anisopA}, and choosing $\varepsilon>0$ sufficiently small, depending only on $N$ and $\mu$, we conclude the proof of Lemma~\ref{lemma complementary estimate2}.
\end{proof}
\begin{cor}\label{cor estimonLmandL2diffA}
There exists $C=C(K, L, \Lambda_{A}, M, N, \alpha, \mu, \sigma,  [A]_{C^{0,\alpha}(\mathbb{R}^{N})}, \|f\|_{L^{\infty}(\mathbb{R}^{N})},  \|Du\|_{C^{0,\sigma}(\smash{\overline{B}_{R_{0}}})})>0$ such that
\[
|\lambda| \leq C R^{\sigma-1}
\]
and
\[
\int_{B_{R}}|Du-Dv|^{2} \diff x^{\prime} \leq C R^{N-1+\frac{2\alpha}{2-\alpha}} + C R^{N-1+2\sigma}\omega^{2}(R).
\]
\end{cor}
\begin{proof}[Proof of Corollary~\ref{cor estimonLmandL2diffA}] The proof follows along the lines of that of Corollary~\ref{cor improvedestonlambda}, the main ingredients being Lemma~\ref{lemma complementary estimate2} and the analogue of  Lemma~\ref{lemma improvedlambda} in the present setting. The latter is proved in the same way as in the case $h(x,\nu)=g(x)\Phi(\nu)$. 
\end{proof}
\section{Proof of Theorem \ref{thm regularity}} \label{Section 5}

In the proof of Theorem~\ref{thm regularity}, we rely on the following extension of Campanato's classical lemma  (see \cite{campanatoAMPA}*{Section 6}, \cite{giaquinta-book}*{Chapter III, Lemma 2.1} and \cite[Lemma~5.13]{GM2012}).

\begin{lemma}\label{lemma iterationlemma}
Let $a>1/2$, $b\geq 0$, $0<\delta<\theta$, $R_{1}>0$, $\tau:=(2a)^{\frac{1}{\delta-\theta}}<1$ and $0 \leq q\leq q_0:=\tau^{\theta}$. Let $\phi,  \psi: (0,R_{1}] \to [0,+\infty)$ be nondecreasing functions such that, for each $0<r\leq R\leq R_{1}$, 
\begin{equation}\label{eq iter1}
\phi(r) \leq a\Bigl(\Bigl(\frac{r}{R}\Bigr)^{\theta}+q\Bigr)\phi(R)+b\psi(R).
\end{equation}
Assume that there exists a constant $\mathscr{L}>0$ such that, for each $k \in \mathbb{N}\setminus \{0\}$ and each $R \in (0,R_{1}]$, 
\begin{equation}\label{eq condforiter1}
\sum_{j=0}^{k-1}\tau^{j\delta}\psi(\tau^{k-1-j}R) \leq \mathscr{L}\psi(\tau^{k+1}R).
\end{equation}
Then, for each $0<r\leq R\leq R_{1}$, we have
\[
\phi(r) \leq \tau^{-\delta}\Bigl(\frac{r}{R}\Bigr)^{\delta}\phi(R)+b\mathscr{L}\psi(r).
\]
\end{lemma}
\begin{rem}\label{rem suffcond}
The condition \eqref{eq condforiter1} holds if and only if there exist constants $\delta_{0} \in (0,\delta)$ and $C>0$ such that, for each $0<r \leq R\leq R_{1}$, 
\begin{equation}\label{eq sufficientcondgeomseq}
\psi(R)\leq C\Bigl(\frac{R}{r}\Bigr)^{\delta_{0}}\psi(r).
\end{equation}
Indeed, using \eqref{eq sufficientcondgeomseq}, one has
\begin{equation*}
\begin{split}
\sum_{j=0}^{k-1}\tau^{j\delta}\psi(\tau^{k-1-j}R) \leq C\tau^{-2\delta_{0}}\sum_{j=0}^{+\infty}\tau^{j(\delta-\delta_{0})}\psi(\tau^{k+1}R) =\frac{C}{\tau^{2\delta_{0}}-\tau^{\delta+\delta_{0}}}\psi(\tau^{k+1}R)=\mathscr{L}\psi(\tau^{k+1}R). 
\end{split}
\end{equation*}
Conversely, assume that \eqref{eq condforiter1} holds. For each $n \in \mathbb{N}$ and each $R \in (0, R_{1}]$, define $S_{n}= \sum_{j=0}^{n}\tau^{j\delta}\psi(\tau^{n-j}R)$. Then $S_{n}=\tau^{n\delta}\sum_{j=0}^{n}\tau^{-j\delta}\psi(\tau^{j}R)$ and for each $n \in \mathbb{N}\setminus \{0\}$,
\begin{equation}\label{eq relationsk}
S_{n+1}-\tau^{\delta}S_{n}=\psi(\tau^{n+1}R) \geq \mathscr{L}^{-1}S_{n-1},
\end{equation}
where the last estimate follows from \eqref{eq condforiter1}. The positive zero of the polynomial $p(t)=t^{2}-\tau^{\delta}t-\mathscr{L}^{-1}$ is $t_{+}=(\tau^{\delta}+\sqrt{\tau^{2\delta}+4\mathscr{L}^{-1}})/2$. Fix $t \in (\tau^{\delta}, \min\{t_{+}, 1\})$. By the mean value theorem, there exists $\delta_{0} \in (0,\delta)$, depending only on $\delta, \tau, \mathscr{L}$, such that $t=\tau^{\delta_{0}}$. By induction, for each $n \in \mathbb{N}$,
\begin{equation}\label{eq induction}
S_{n} \geq t^{n} S_{0}. 
\end{equation}
Indeed, if $n=0$, then \eqref{eq induction} holds. Assume that \eqref{eq induction} is valid for each $k \in \{1, \dotsc, n\}$. Then, using \eqref{eq relationsk} and the induction hypothesis, we have 
\begin{equation*}
S_{n+1}\geq \tau^{\delta}t^{n}S_{0}+\mathscr{L}^{-1}t^{n-1}S_{0}=t^{n-1}S_{0}(\tau^{\delta}t+\mathscr{L}^{-1}) \geq t^{n+1}S_{0},
\end{equation*}
since $p<0$ on $(0, t_{+})$. This implies \eqref{eq induction}. Let $0<r\leq R\leq R_{1}$ and $n \in \mathbb{N}$ be such that $\tau^{n+1}R\leq r \leq \tau^{n}R$. Using  \eqref{eq condforiter1}, \eqref{eq induction}, and recalling that $S_{0}=\psi(R)$, $t=\tau^{\delta_{0}}$ and $\psi$ is nondecreasing, we obtain
\begin{equation*}
\psi(R)\leq t^{-n}S_{n} \leq  \mathscr{L}\tau^{-\delta_{0}n}\psi(\tau^{n+2}R) \leq  \mathscr{L} \Bigl(\frac{R}{r}\Bigr)^{\delta_{0}} \psi(r),
\end{equation*}
which yields \eqref{eq sufficientcondgeomseq}.
\end{rem}
\begin{proof}[Proof of Lemma~\ref{lemma iterationlemma}]
Let $0<r \leq R\leq R_{1}$. Since $0\leq q\leq \tau^{\theta}$, applying \eqref{eq iter1} with $r=\tau R$, we have
\[
\phi(\tau R) \leq a(\tau^{\theta}+q)\phi(R)+b\psi(R) \leq 2a\tau^{\theta}\phi(R)+b\psi(R) \leq \tau^{\delta}\phi(R)+b\psi(R). 
\]
Similarly, 
\begin{align*}
\phi(\tau^{2} R)  &\leq \tau^{\delta}\phi(\tau R)+b\psi(\tau R)\\
&\leq \tau^{2\delta}\phi(R)+ b(\psi(\tau R)+\tau^{\delta}\psi(R)).
\end{align*}
In general, for each $k \in \mathbb{N}\setminus \{0\}$, using \eqref{eq condforiter1}, we obtain 
\begin{equation}\label{eq iter2}
\begin{split}
\phi(\tau^{k} R)  &\leq \tau^{\delta}\phi(\tau^{k-1} R)+b\psi(\tau^{k-1} R)\\
&\leq \tau^{k\delta}\phi(R)+b\sum_{j=0}^{k-1}\tau^{j\delta}\psi(\tau^{k-1-j}R)\\
& \leq  \tau^{-\delta}\tau^{(k+1)\delta}\phi(R)+b\mathscr{L}\psi(\tau^{k+1}R).
\end{split}
\end{equation}
Since $0<r\leq R\leq R_{1}$, there exists $k \in \mathbb{N}$ such that $\tau^{k+1}R\leq r\leq \tau^{k}R$. Then, in view of \eqref{eq iter2} and the fact that $\phi, \psi$ are nondecreasing, the following holds
\begin{align*}
\phi(r) &\leq \phi(\tau ^{k} R) \leq \tau^{-\delta}\Bigl(\frac{r}{R}\Bigr)^{\delta}\phi(R)+b\mathscr{L}\psi(r),
\end{align*}
which completes our proof of Lemma~\ref{lemma iterationlemma}. 
\end{proof}

Next, we collect some illustrative applications of Lemma~\ref{lemma iterationlemma} and Remark~\ref{rem suffcond} to specific choices of the perturbation $\psi$.

\begin{cor}\label{cor examples}
Let $\beta>0$ and $\omega:[0, R_{1}]\to [0,+\infty)$ be a nondecreasing subadditive function. Then the following assertions hold. 
\begin{enumerate}[label=(\roman*)]
\item \label{item 0} Let $\psi(r)=r^{\beta}\omega^{2}(r)$. Then \eqref{eq sufficientcondgeomseq} holds if and only if there exist $\delta_{0} \in (0, \delta)$ and $C>0$ such that for each $0<r\leq R\leq R_{1}$,
\begin{equation}\label{eq conditiononomega2}
\omega(R)\leq C\Bigl(\frac{R}{r}\Bigr)^{\frac{\delta_{0}-\beta}{2}} \omega(r).  
\end{equation}
If $0<\beta<\delta_{0}<\delta<\theta$, then the conclusion of Lemma~\ref{lemma iterationlemma} holds, provided that \eqref{eq iter1} and \eqref{eq conditiononomega2} are valid.
\item \label{item 1} Let $0<\kappa <\theta -\beta$ and $\psi(r)=r^{\beta}\omega^{\kappa}(r)$. Then $\psi$ satisfies \eqref{eq sufficientcondgeomseq} with $\delta_{0}=\beta+\kappa$ and the conclusion of Lemma~\ref{lemma iterationlemma} holds for each $\delta \in (\beta+\kappa, \theta)$, provided that \eqref{eq iter1} is valid. 
\item \label{item 2} Let $\gamma>0$, $\beta+2\gamma<\theta$,  $\omega(r)=r^{\gamma}$ and $\psi(r)=r^{\beta}\omega^{2}(r)$. Then $\psi$ satisfies \eqref{eq sufficientcondgeomseq} with $\delta_{0}=\beta+2\gamma$, and the conclusion of Lemma~\ref{lemma iterationlemma} holds for each $\delta \in (\beta+2\gamma, \theta)$, provided that \eqref{eq iter1} is valid. 
\item \label{item 3} Let $\kappa>0$, $\beta< \theta$, $R_{1}=1/e$, $\omega(r)=|\ln(r)|^{-\kappa}$ and $\psi(r)=r^{\beta}\omega^{2}(r)$. Then for each $\varepsilon>0$, $\psi$ satisfies \eqref{eq sufficientcondgeomseq} with $\delta_{0}=\beta+\varepsilon$, and the conclusion of Lemma~\ref{lemma iterationlemma} holds for each $\delta \in (\beta, \theta)$, provided that \eqref{eq iter1} is valid. 
\item \label{item 4} Let $\gamma>0$, $\beta+2\gamma<\theta$, $\kappa>0$, $R_{1}=1/e$, $\omega(r)=r^{\gamma}|\ln(r)|^{-\kappa}$ and $\psi(r)=r^{\beta}\omega^{2}(r)$. Then for each $\varepsilon>0$, $\psi$ satisfies \eqref{eq sufficientcondgeomseq} with $\delta_{0}=\beta+2\gamma+\varepsilon$, and the conclusion of Lemma~\ref{lemma iterationlemma} holds for each $\delta \in (\beta+2\gamma, \theta)$, provided that \eqref{eq iter1} is valid. 
\item \label{item 5} Let $\psi_{1}, \psi_{2}: (0, R_{1}]\to [0, +\infty)$ be nondecreasing functions satisfying \eqref{eq condforiter1}. Then the conclusion of Lemma~\ref{lemma iterationlemma} holds, with $\psi=\psi_{1}+\psi_{2}$, provided that \eqref{eq iter1} is valid. 
\end{enumerate}
\end{cor}
\begin{proof}[Proof of Corollary~\ref{cor examples}]

Since $\omega$ is nondecreasing and subadditive, for each $0< r\leq R\leq R_{1}$, we have
\begin{equation*}
\begin{split}
\psi(R)=R^{\beta}\omega^{\kappa}\Bigl(\frac{R}{r}r\Bigr) \leq 2^{\kappa}R^{\beta}\Bigl(\frac{R}{r}\Bigr)^{\kappa}\omega^{\kappa}(r)=2^{\kappa}\Bigl(\frac{R}{r}\Bigr)^{\beta+\kappa}\psi(r),
\end{split}
\end{equation*}
which yields \ref{item 1}. The proofs of \ref{item 0}, \ref{item 2} and \ref{item 5} are straightforward. To prove \ref{item 3}, for each $\varepsilon>0$, we set 
\[
C=\max\Bigl\{\Bigl(\frac{2\kappa}{\varepsilon}\Bigr)^{2\kappa}e^{-\varepsilon\bigl(\frac{2\kappa}{\varepsilon}-1\bigr)}, 1\Bigr\}.
\]
Then for each $0<r\leq R\leq 1/e$,
\[
\Bigl(\frac{|\ln(r)|}{|\ln(R)|}\Bigr)^{2\kappa} \leq C\Bigl(\frac{R}{r}\Bigr)^{\varepsilon}
\]
and hence 
\[
\psi(R)\leq C\Bigl(\frac{R}{r}\Bigr)^{\beta+\varepsilon}\psi(r),
\]
which yields \eqref{eq sufficientcondgeomseq} with $\delta_{0}=\beta+\varepsilon$. If $\beta+\varepsilon<\delta <\theta$, we conclude by applying Remark~\ref{rem suffcond}.  The assertion \ref{item 4} is a direct consequence of \ref{item 3}.  This completes the proof of Corollary~\ref{cor examples}.
\end{proof}
\subsection{Proof of Theorem \ref{thm regularity} in the case \texorpdfstring{$h(x,\nu)=g(x)\Phi(\nu)$}{}}

We now prove the case $h(x,\nu)=g(x)\Phi(\nu)$ of our main theorem. We recall that $u$ locally represents the reduced boundary $\partial^* E$ around a regular point, and that $u \in C^{1, \sigma}(\smash{\overline{B}_{R_0}})$, with $\sigma = \frac{\alpha}{2N(1-\alpha)+2\alpha}$.

\begin{proof}[Proof of Theorem \ref{thm regularity} -- case \ref{P case T1.4}]
Let $R_{*} \in (0,R_{0}]$ be given by Proposition~\ref{lemma propregofv}~\ref{cap constraints and decay} applied with $a=a_{K, \Phi}$. Let $R \in (0,R_{*}]$ and $v\in W^{1,2}(B_{R})$ be given by Lemma~\ref{lemma existmincomp}. Using \eqref{eq variance min}, \eqref{eq simple2inequality},  Proposition~\ref{lemma propregofv}~\ref{cap constraints and decay} (see \eqref{eq initialdecayduetoGGplusgainfromf}) and Corollary~\ref{cor improvedestonlambda}, for each ball $B_{\varrho}(x^{\prime}_{0})\subset B_{R}$ and each $0<r\leq t \leq \varrho$, we deduce the following
\begin{equation}\label{eq transf}
\begin{split}
\int_{B_{r}(x^{\prime}_{0})}&|Du-(Du)_{B_{r}(x^{\prime}_{0})}|^{2} \diff x^{\prime} \leq \int_{B_{r}(x^{\prime}_{0})}|Du-(Dv)_{B_{r}(x^{\prime}_{0})}|^{2}\diff x^{\prime} \\
&\leq  2\int_{B_{r}(x^{\prime}_{0})}|Dv-(Dv)_{B_{r}(x^{\prime}_{0})}|^{2} \diff x^{\prime} + 2\int_{B_{R}}|Du-Dv|^{2}\diff x^{\prime} \\ 
& \leq C_{1}\Bigl(\frac{r}{t}\Bigr)^{2} \Bigl(\Bigl(\frac{r}{t}\Bigr)^{N-1}+\Bigl(\frac{t}{\varrho}\Bigr)^{2\sigma}\Bigr) \int_{B_{t}(x^{\prime}_{0})}|Dv-(Dv)_{B_{t}(x^{\prime}_{0})}|^{2} \diff x^{\prime} + 
C_{1}\varrho^{N-1+2\sigma}\omega^{2}(\varrho)\\
& \qquad + C_{1}R^{N-1+\frac{2\alpha}{2-\alpha}} + C_{1}R^{N-1+2\sigma}\omega^{2}(R).
\end{split}
\end{equation}
Using again \eqref{eq variance min}, \eqref{eq simple2inequality} and Corollary~\ref{cor improvedestonlambda}, for each ball $B_{\varrho}(x^{\prime}_{0})\subset B_{R}$ and each $0<r\leq t \leq \varrho$, we obtain
\begin{align*}
\int_{B_{r}(x^{\prime}_{0})}|Du-(Du)_{B_{r}(x^{\prime}_{0})}|^{2}\diff x^{\prime} &  \leq C_{2}\Bigl(\frac{r}{t}\Bigr)^{2}  \Bigl(\Bigl(\frac{r}{t}\Bigr)^{N-1}+\left(\frac{t}{\varrho}\right)^{2\sigma}\Bigr) \int_{B_{t}(x^{\prime}_{0})}|Du-(Du)_{B_{t}(x^{\prime}_{0})}|^{2} \diff x^{\prime} \\ & \qquad + C_{2}R^{N-1+\frac{2\alpha}{2-\alpha}} + C_{2}R^{N-1+2\sigma}\omega^{2}(R).
\end{align*}
In particular, if $x^{\prime}_{0} \in B_{R/2}$, $\varrho=R/2$, $\varepsilon_{0} \in (0,1/2)$ and $t=\varepsilon_{0}R$, then, for each $r \in (0, \varepsilon_{0}R]$,
\begin{equation}\label{eq almostfinal1}
\begin{split}
\int_{B_{r}(x^{\prime}_{0})}|Du-(Du)_{B_{r}(x^{\prime}_{0})}|^{2}\diff x^{\prime}& \leq C_{3} \Bigl(\Bigl(\frac{r}{R}\Bigr)^{N+1}+\varepsilon_{0}^{N-1+2\sigma}\Bigr) \int_{B_{\varepsilon_{0}R}(x^{\prime}_{0})}|Du-(Du)_{B_{\varepsilon_{0}R}(x_{0}^{\prime})}|^{2} \diff x^{\prime} \\ & \qquad  + C_{3}R^{N-1+\frac{2\alpha}{2-\alpha}} + C_{3}R^{N-1+2\sigma}\omega^{2}(R).
\end{split}
\end{equation}
Let $q_{0}=\tau^{N+1} \in (0,1)$ be the constant of Lemma~\ref{lemma iterationlemma}. We may assume that $\varepsilon_{0}\in (0,1/2)$ is small enough so that $\varepsilon_{0}^{N-1+2\sigma}\leq q_{0}$. In view of  \eqref{eq variance min}, \eqref{eq simple2inequality} and \eqref{eq almostfinal1},  for each $R \in (0,R_{*}]$, each $x^{\prime}_{0} \in B_{R/2}$ and each $r \in (0, R/2]$,
\begin{equation*}
\begin{split}
\int_{B_{r}(x^{\prime}_{0})}|Du-(Du)_{B_{r}(x^{\prime}_{0})}|^{2}\diff x^{\prime}& \leq C_{4} \Bigl(\Bigl(\frac{r}{R}\Bigr)^{N+1}+\varepsilon_{0}^{N-1+2\sigma}\Bigr) \int_{B_{R/2}(x^{\prime}_{0})}|Du-(Du)_{B_{R/2}(x_{0}^{\prime})}|^{2} \diff x^{\prime} \\ & \qquad  + C_{4}R^{N-1+\frac{2\alpha}{2-\alpha}} + C_{4}R^{N-1+2\sigma}\omega^{2}(R).
\end{split}
\end{equation*}
Inasmuch as $\sigma <1/2$, we have $2-2\sigma>1$. Let $\kappa \in (0, 2-2\sigma)$. Since $\omega$ is nondecreasing, \[\omega^{2}(R)\leq \omega^{2-\kappa}(R_0)\omega^\kappa(R).\]  Then for each $R \in (0,R_{0}]$, each $x^{\prime}_{0} \in B_{R/2}$ and each $r \in (0, R/2]$,
\begin{equation}\label{eq almostfinal1new}
\begin{split}
\int_{B_{r}(x^{\prime}_{0})}|Du-(Du)_{B_{r}(x^{\prime}_{0})}|^{2}\diff x^{\prime}& \leq C_{4} \Bigl(\Bigl(\frac{r}{R}\Bigr)^{N+1}+\varepsilon_{0}^{N-1+2\sigma}\Bigr) \int_{B_{R/2}(x^{\prime}_{0})}|Du-(Du)_{B_{R/2}(x_{0}^{\prime})}|^{2} \diff x^{\prime} \\ & \qquad  + C_{5}R^{N-1+\frac{2\alpha}{2-\alpha}} +C_{5}R^{N-1+2\sigma} \omega^{\kappa}(R).
\end{split}
\end{equation}
 Let $\theta=N+1$, $\psi_{1}(r):=r^{N-1+\frac{2\alpha}{2-\alpha}}$, $\psi_{2}(r):=r^{N-1+2\sigma}\omega^{\kappa}(r)$, $$\phi(r):= \int_{B_{r}(x^{\prime}_{0})}|Du-(Du)_{B_{r}(x^{\prime}_{0})}|^{2}\diff x^{\prime} \quad \text{and} \quad \psi(r):=\psi_{1}(r)+\psi_{2}(r).$$ Since $\omega$ is nondecreasing and subadditive, in view of the assertions \ref{item 1}, \ref{item 2}, \ref{item 5} of Corollary~\ref{cor examples} and \eqref{eq almostfinal1new}, the conclusion of Lemma~\ref{lemma iterationlemma} holds for every $\delta<N+1$ such that $N+1-\delta$ is sufficiently small, with $\phi$ and $\psi$ defined as above. Thus, by Lemma~\ref{lemma iterationlemma}, for each $x^{\prime}_{0} \in B_{R/2}$ and each $r \in (0, R/2]$, 
\begin{equation*}
\begin{split}
\int_{B_{r}(x^{\prime}_{0})}|Du-(Du)_{B_{r}(x^{\prime}_{0})}|^{2}\diff x^{\prime} &\leq C_{6} \Bigl(\frac{r}{R}\Bigr)^{\delta}\int_{B_{R/2}(x^{\prime}_{0})}|Du-(Du)_{B_{R/2}(x^{\prime}_{0})}|^{2} \diff x^{\prime}\\ & \qquad + C_{6} r^{N-1+\frac{2\alpha}{2-\alpha}} + C_{6}r^{N-1+2\sigma}\omega^{\kappa}(r)\\
& \leq C_{7}r^{N-1} \max\{r^{\frac{2\alpha}{2-\alpha}}; r^{2\sigma} \omega^{\kappa}(r)\},
\end{split}
\end{equation*}
where, without loss of generality, we assume that $r^{\delta}\leq r^{N-1}\max\{r^{\frac{2\alpha}{2-\alpha}}; r^{2\sigma} \omega^{\kappa}(r)\}$ for each $r \in (0,R/2]$. Using this and Jensen's inequality, for each $x^{\prime}_{0} \in B_{R/2}$ and each $r \in (0, R/2]$, we have 
\begin{equation*}
\int_{B_{r}(x^{\prime}_{0})}|Du-(Du)_{B_{r}(x^{\prime}_{0})}|\diff x^{\prime} \leq C_{8}r^{N-1}\max\{r^{\frac{\alpha}{2-\alpha}}; r^{\sigma} \omega^{\kappa/2}(r)\}.
\end{equation*}
Then, by \cite{ASNSP_1965}*{Corollary 1}, $u \in C^{1,\varphi}$ on $B_{R/2}$ (see Definition~\ref{defn phi-regularity class}), with $\varphi(t)=\max\{t^{\frac{\alpha}{2-\alpha}}; t^{\sigma}\omega^{\kappa/2}(t)\}$, which means that $Du$ has a modulus of continuity $\vartheta$ satisfying the estimate 
\begin{equation*}
\vartheta(r) \leq C_{9} \int_{0}^{r}\varphi(t)\frac{\diff t}{t}
\end{equation*}
for all sufficiently small $r>0$. Moreover, if there exist $C>0$ and $\eta \in (0,1-\sigma)$ such that $\omega$ satisfies the estimate 
\[
\omega(\varrho) \leq C\Bigl(\frac{\varrho}{r}\Bigr)^{\eta} \omega(r) 
\]
for each $0<r\leq \varrho\leq R/2$, then, in view of Corollary~\ref{cor examples}~\ref{item 0}, we conclude that $u \in C^{1,\varphi}$ on $B_{R/2}$, with $\varphi(t)=\max\{t^{\frac{\alpha}{2-\alpha}}; t^{\sigma}\omega(t)\}$. This completes our proof of Theorem~\ref{thm regularity} in the case \ref{P case T1.4}.
\end{proof}
\subsection{Proof of Theorem~\ref{thm regularity} in the case \texorpdfstring{$h(x,\nu)=\langle A(x)\nu,\nu\rangle^{1/2}$}{}}
We recall that $u \in C^{1, \sigma}(\smash{\overline{B}_{R_0}})$ with $\sigma = \frac{\alpha}{4N(1-\alpha)+4\alpha}$.
\begin{proof}[Proof of Theorem~\ref{thm regularity}--case~\ref{A case T1.4}] 
The proof follows along the same lines as in the case $h(x, \nu)=g(x)\Phi(\nu)$, with Corollary~\ref{cor estimonLmandL2diffA} replacing Corollary~\ref{cor improvedestonlambda}. 
\end{proof}  

\section{Proof of Theorem \ref{thm optimal}} \label{Section 6}
We can finally give the proof of Theorem \ref{thm optimal}.
\begin{proof}[Proof of Theorem \ref{thm optimal}]
In view of Remark~\ref{rem improvement when f is H}, the estimates provided by Proposition~\ref{lemma propregofv} and Corollaries~\ref{cor improvedestonlambda}, \ref{cor estimonLmandL2diffA} remain valid, and hence the conclusion of Theorem~\ref{thm regularity} holds in the present setting. Thus, according to Theorem~\ref{thm regularity} and  \cite{Campanato}*{Teorema I.2} (see also \cite[Chapter~III, Theorem~1.2]{giaquinta-book}, \cite[Theorem~5.5]{GM2012}), we have that 
\begin{equation}\label{opt}
u\in C^{1, \min\{\frac{\alpha}{2-\alpha}; \sigma + \frac{\gamma}{2}\}}(B_{R/2}),
\end{equation} where $\sigma=\frac{\alpha}{2N(1-\alpha)+2\alpha}$ in the case $h(x)=g(x)\Phi(\nu)$, and $\sigma=\frac{\alpha}{4N(1-\alpha)+4\alpha}$ in the case $h(x)=\langle A(x)\nu,\nu\rangle^{1/2}$.
Now, we can follow the same iterative procedure as in \cite{BCS_2023}: setting $\sigma_j \coloneqq \sigma + {j\,\gamma/2}$, we can iteratively apply Proposition~\ref{lemma propregofv}  and Corollaries~\ref{cor improvedestonlambda}, \ref{cor estimonLmandL2diffA}, with $u\in C^{1, \sigma_j}$ and plug the new improved estimate \eqref{opt} (with $\sigma_j>\sigma$ in place of $\sigma$) into \eqref{eq transf} and \eqref{eq almostfinal1}. After a finite number of steps, we reach the exponent $\frac{\alpha}{2-\alpha}$.  This concludes the proof of Theorem \ref{thm optimal}.

\end{proof}

\section*{Acknowledgments}
    B. B. is a Chargé de Recherches of the Fonds de la Recherche Scientifique -- FNRS, and was partially supported by PRIN 2022 project 2022R537CS \emph{"$NO^3$ - Nodal Optimization, NOnlinear elliptic equations, NOnlocal geometric problems, with a focus on regularity"}, CUP: J53D23003850006, founded by the European Union - Next Generation EU. E. C. and E. M. M. are members of the {\em Gruppo Nazionale per l'Analisi Ma\-te\-ma\-ti\-ca, la Probabilit\`a e le loro Applicazioni} (GNAMPA) of the {\em Istituto Nazionale di Alta Matematica} (INdAM). E. M. M. is partially supported by the INdAM--GNAMPA Project \emph{Ottimizzazione Geometrica e Frontiere Libere}, CUP: E5324001950001.
    
  \appendix
\section{Auxiliary results}
The next result refines \cite[Theorem~8.15]{PDE}; its proof relies on the so-called Moser iteration. 
\begin{lemma}\label{lemma boundedness}
Let $\gamma \in (0,1)$, $\lambda \in \mathbb{R}$, $L>0$, $N \in \mathbb{N}\setminus \{0,1\}$, $\mu>0$, $f \in C^{0, \gamma}(\smash{\overline{B}_{R}} \times \mathbb{R})$,  $u \in W^{1,\infty}(B_{R})$,
\begin{equation}\label{eq linftyestimationfonimofu}
T:=\|f(\cdot, u)\|_{L^{\infty}(B_{R})},
\end{equation}
 and $a \in C^{2}(\mathbb{R}^{N-1})$ be such that for any $x^{\prime}, \xi^{\prime} \in \mathbb{R}^{N-1}$, 
\begin{equation}\label{eq ellipticityaHolder}
\langle D^{2}a(x^{\prime}) \xi^{\prime}, \xi^{\prime} \rangle \geq \mu |\xi^{\prime}|^{2}
\end{equation}
and
\begin{equation}\label{eq firstorderaestimate}
|Da(x^{\prime})| \leq L(1+|x^{\prime}|).
\end{equation}
Let $v \in W^{1,2}(B_{R})$ be a weak solution to the Dirichlet problem  
\begin{equation}\label{eq DirichletproblemHolderf}
\begin{cases}
\mathrm{div}(Da(Dv)) =   \lambda f(\cdot, v) \,\ \text{in} \,\ B_{R},\\
v  - u \in W^{1,2}_{0}(B_{R}),
\end{cases}
\end{equation}
which means that 
\begin{equation*}
\int_{B_{R}}\langle Da(Dv), D\varphi  \rangle \diff x^{\prime} + \lambda \int_{B_{R}}f(x^{\prime}, v)\varphi \diff x^{\prime}=0
\end{equation*}
for each $\varphi \in W^{1,2}_{0}(B_{R})$. Assume that there exists a constant $C_{0}>0$ such that 
\begin{equation}\label{eq estonL2normofDv}
\int_{B_{R}}|Dv|^{2} dx^{\prime} \leq C_{0} R^{N-1}.
\end{equation}
Then there exists $C=C(C_{0}, L, N, \hat{N}, T, \gamma,  \mu, \max\{R^{\gamma}, 1\}, [f]_{C^{0,\gamma}}, \|D u\|_{L^{\infty}(B_{R})})>0$ such that if $N\geq 3$, then
\begin{equation}\label{eq linftyboundCRonabsofvminusu}
\|v-u\|_{L^{\infty}(B_{R})} \leq C\max \Bigl\{1, \sqrt{R|\lambda|}\Bigr\}^{\frac{\hat{N}}{2}}R,
\end{equation}
where $\hat{N}$ is an arbitrary constant greater than or equal to $2$ if $N=3$ and $\hat{N}=N-1$ if $N>3$. If $N=2$, then
\begin{equation}\label{eq linftybounddim1}
\|v-u\|_{L^{\infty}(B_{R})} \leq C^{\prime}R,
\end{equation}
where $C^{\prime}=C^{\prime}(C_{0}, \|Du\|_{L^{\infty}(B_{R})})>0$. 
\end{lemma}
\begin{proof}
If $N=2$, then, using Morrey's inequality and \eqref{eq estonL2normofDv}, we obtain the following chain of estimates
\begin{equation*}
\begin{split}
\|v-u\|_{L^{\infty}(B_{R})} & \leq \sqrt{2R} [v-u]_{C^{0,1/2}(B_{R})} \\
& \leq \sqrt{2R} \|Dv-Du\|_{L^{2}(B_{R})} \\
& \leq \sqrt{2R} (\|Dv\|_{L^{2}(B_{R})} + \|Du\|_{L^{2}(B_{R})}) \\
& = (\sqrt{2C_{0}} + 2\|Du\|_{L^{\infty}(B_{R})})R,
\end{split}
\end{equation*}
which yields \eqref{eq linftybounddim1}.

Now let $N\geq 3$ and $\eta:=[f]_{C^{0,\gamma}}$. Without loss of generality, we assume that $\eta>0$.  Observe that $v \in W^{1,2}(B_{R})$ solves \eqref{eq DirichletproblemHolderf} if and only if the function $\widetilde{v}(\cdot)=R^{-1}v(R\cdot)$ solves the following Dirichlet problem
\begin{equation}\label{eq Dirichletrescaledcomp}
\begin{cases}
\mathrm{div}(Da(D\widetilde{v}))=\widetilde{\lambda}\, \widetilde{f}(\cdot, \widetilde{v}) \,\ \text{in} \,\ B_{1}, \\
\widetilde{v}-\widetilde{u} \in W^{1,2}_{0}(B_{1}),
\end{cases}
\end{equation}
where $\widetilde{\lambda}=R\lambda$, $\widetilde{f}(\cdot, \cdot)=f(R\cdot, R\cdot)$ and $\widetilde{u}(\cdot)=R^{-1}u(R\cdot)$. Then the estimate \[\|\widetilde{v}-\widetilde{u}\|_{L^{\infty}(B_{1})} \leq C \max \Bigl\{1, \sqrt{|\widetilde{\lambda}|}\Bigr\}^{\frac{\hat{N}}{2}}\] for some constant $C=C(C_{0}, L, N, \hat{N}, T, \gamma,  \mu, \max\{R^{\gamma}, 1\}, [f]_{C^{0,\gamma}}, \|D \widetilde{u}\|_{L^{\infty}(B_{1})})>0$ is equivalent to \eqref{eq linftyboundCRonabsofvminusu}. For $\beta \geq 1$ and $b\geq \eta$, define the function $F \in C^{1}([\eta, +\infty))$ by setting $F(s)=s^{\beta}-\eta^{\beta}$ for $s \in [\eta, b]$ and taking $F$ to be linear for $s \geq b$. We define $\widetilde{w}=(\widetilde{v}-\widetilde{u})_{+}+\eta$ and $G(\widetilde{w})=\int_{\eta}^{\widetilde{w}}|F^{\prime}(s)|^{2}\diff s$. Then $G(\widetilde{w}) \in W^{1,2}_{0}(B_{1})$ by the chain rule \cite{PDE}*{Theorem~7.8} and the fact that $(\widetilde{v}-\widetilde{u})_{+} \in W^{1,2}_{0}(B_{1})$. Using $G(\widetilde{w})$ as a test function in \eqref{eq Dirichletrescaledcomp}, we obtain
\begin{equation}\label{eq 30ie023kri4k3i0r}
\int_{B_{1}} \langle Da(D\widetilde{v}), D(\widetilde{v}-\widetilde{u})_{+}\rangle |F^{\prime}(\widetilde{w})|^{2} \diff \widetilde{x}^{\prime} =- \widetilde{\lambda} \int_{B_{1}}\widetilde{f}(\widetilde{x}^{\prime}, \widetilde{v}) G(\widetilde{w}) \diff \widetilde{x}^{\prime}.
\end{equation}
Since $a \in C^{2}(\mathbb{R}^{N-1})$, we have
\begin{equation}\label{eq FTC}
\begin{split}
Da(D\widetilde{v})-Da(D\widetilde{u})&=\int_{0}^{1}\frac{\diff}{\diff t} Da(D\widetilde{u}+t(D\widetilde{v}-D\widetilde{u})) \diff t\\
&=\int_{0}^{1}D^{2}a(D\widetilde{u}+t(D\widetilde{v}-D\widetilde{u}))(D\widetilde{v}-D\widetilde{u})\diff t\\
&=:A(D\widetilde{v}-D\widetilde{u}).
\end{split}
\end{equation}
Combining   \eqref{eq ellipticityaHolder} and \eqref{eq FTC} yields
\begin{equation}\label{eq ellcondAfromFTC}
I:=\mu \int_{B_{1}}|D(\widetilde{v}-\widetilde{u})_{+}|^{2} |F^{\prime}(\widetilde{w})|^{2} \diff \widetilde{x}^{\prime} \leq \int_{B_{1}}\langle A(D \widetilde{v}-D\widetilde{u}), D(\widetilde{v}-\widetilde{u})_{+}\rangle |F^{\prime}(\widetilde{w})|^{2} \diff x^{\prime}.
\end{equation}
In view of \eqref{eq 30ie023kri4k3i0r} and \eqref{eq ellcondAfromFTC},
\begin{equation}\label{eq abigchainofestimatesapp}
\begin{split}
I &\leq |\widetilde{\lambda}| \int_{B_{1}}(|\widetilde{f}(\widetilde{x}^{\prime}, \widetilde{v})-\widetilde{f}(\widetilde{x}^{\prime}, \widetilde{u})|+|\widetilde{f}(\widetilde{x}^{\prime}, \widetilde{u})|)G(\widetilde{w}) \diff \widetilde{x}^{\prime}  +\int_{B_{1}}|\langle Da(D\widetilde{u}), D(\widetilde{v}-\widetilde{u})_{+} \rangle | |F^{\prime}(\widetilde{w})|^{2} \diff \widetilde{x}^{\prime} \\
& \leq |\widetilde{\lambda}| \max\{R^{\gamma}, 1\} \eta \int_{B_{1}}(\widetilde{v}-\widetilde{u})_{+}^{\gamma}G(\widetilde{w}) \diff \widetilde{x}^{\prime}+|\widetilde{\lambda}| T \int_{B_{1}}G(\widetilde{w})\diff \widetilde{x}^{\prime} \\
& \quad \quad +L(1+\|D\widetilde{u}\|_{L^{\infty}(B_{1})})\int_{B_{1}}|D(\widetilde{v}-\widetilde{u})_{+} | |F^{\prime}(\widetilde{w})|^{2} \diff \widetilde{x}^{\prime} \\
& \leq |\widetilde{\lambda}| \max\{R^{\gamma}, 1\} \eta^{\gamma-1} \int_{B_{1}}\widetilde{w}G(\widetilde{w}) \diff \widetilde{x}^{\prime} +|\widetilde{\lambda}| T \eta^{-1} \int_{B_{1}}\widetilde{w}G(\widetilde{w})\diff \widetilde{x}^{\prime} \\
& \quad \quad +\frac{\mu}{2}\int_{B_{1}}|D(\widetilde{v}-\widetilde{u})_{+}|^{2} |F^{\prime}(\widetilde{w})|^{2}\diff \widetilde{x}^{\prime} + C_{1} \int_{B_{1}}|F^{\prime}(\widetilde{w})|^{2} \diff \widetilde{x}^{\prime}\\
& \leq  (\max\{R^{\gamma}, 1\} \eta^{\gamma-1} +T \eta^{-1} ) |\widetilde{\lambda}|\int_{B_{1}}\widetilde{w}^{2}G^{\prime}(\widetilde{w}) \diff \widetilde{x}^{\prime} + C_{1}\eta^{-2} \int_{B_{1}}|\widetilde{w}F^{\prime}(\widetilde{w})|^{2} \diff \widetilde{x}^{\prime}+\frac{I}{2}\\
& =: C_{2}(1+ |\widetilde{\lambda}|)\int_{B_{1}}|\widetilde{w}F^{\prime}(\widetilde{w})|^{2} \diff \widetilde{x}^{\prime} + \frac{I}{2}. 
\end{split}
\end{equation}
In the above chain of estimates we have used: the triangle inequality; the fact that \[[\widetilde{f}]_{C^{0,\gamma}}=R^{\gamma}[f]_{C^{0,\gamma}} \leq \max\{R^{\gamma}, 1\}[f]_{C^{0,\gamma}};\] \eqref{eq linftyestimationfonimofu}; the Cauchy-Schwarz inequality; \eqref{eq firstorderaestimate}; the fact that $(\widetilde{v}-\widetilde{u})_{+}^{\gamma} \leq \widetilde{w}^{\gamma}=\eta^{\gamma}(\widetilde{\omega} \eta^{-1})^{\gamma} \leq \eta^{\gamma}(\widetilde{\omega} \eta^{-1})=\eta^{\gamma-1}\widetilde{\omega}$ (in particular, $\widetilde{\omega} \eta^{-1} \geq 1$); Young's inequality; the facts that $G(\widetilde{w}) \leq \widetilde{w}G^{\prime}(\widetilde{w})$ and $G^{\prime}(\widetilde{w})=|F^{\prime}(\widetilde{w})|^{2}$. 
By virtue of \eqref{eq abigchainofestimatesapp},
\begin{equation}\label{eq 0u8rj4r9u34hjr39}
\int_{B_{1}}|DF(\widetilde{w})|^{2} \diff \widetilde{x}^{\prime} \leq C_{3}(1+ |\widetilde{\lambda}|)\int_{B_{1}}|\widetilde{w}F^{\prime}(\widetilde{w})|^{2} \diff \widetilde{x}^{\prime},
\end{equation}
where $C_{3}=C_{3}(L, T, \gamma, \mu, \max\{R^{\gamma}, 1\}, [f]_{C^{0,\gamma}}, \|D\widetilde{u}\|_{L^{\infty}(B_{1})})>0$. By the Sobolev inequality (see, for instance, \cite[Theorem 7.10]{PDE}), we get
\begin{equation*}
\begin{split}
\|F(\widetilde{w})\|_{L^{\frac{2\hat{N}}{\hat{N}-2}}(B_{1})} &\leq \begin{cases}
C_{4}\|DF(\widetilde{w})\|_{L^{2}(B_{1})} \,\ \text{if} \,\ N=3,\\
C_{5}\|DF(\widetilde{w})\|_{L^{2}(B_{1})} \,\ \text{if} \,\ N>3
\end{cases}\\
& \leq C_{6}\|DF(\widetilde{w})\|_{L^{2}(B_{1})},
\end{split}
\end{equation*}
where $C_{4}=C_{4}(\hat{N})>0$, $C_{5}=C_{5}(N)>0$ and $C_{6}=C_{6}(N, \hat{N})>0$. Recalling the definition of $F$ and letting $b$ tend to $+\infty$ in \eqref{eq 0u8rj4r9u34hjr39}, we obtain
\begin{equation}\label{eq a104rk054jtj540jt093}
\begin{split}
\|F(\widetilde{w})\|^{2}_{L^{\frac{2\hat{N}}{\hat{N}-2}}(B_{1})} &\leq C_{7}(1+|\widetilde{\lambda}|)\beta^{2}\|\widetilde{w}^{\beta}\|_{L^{2}(B_{1})}^{2}.
\end{split}
\end{equation}
Using the triangle inequality and the definition of $F$, we obtain
\begin{equation}\label{eq mf430jf0340kjf02k0k}
\begin{split}
\|\widetilde{w}^{\beta}\|_{L^{\frac{2\hat{N}}{\hat{N}-2}}(B_{1})} &\leq \|F(\widetilde{w})\|_{L^{\frac{2\hat{N}}{\hat{N}-2}}(B_{1})}+\|\eta^{\beta}\|_{L^{\frac{2\hat{N}}{\hat{N}-2}}(B_{1})}\\
& \leq \|F(\widetilde{w})\|_{L^{\frac{2\hat{N}}{\hat{N}-2}}(B_{1})} + |B_{1}|^{-\frac{1}{\hat{N}}}\|\widetilde{w}^{\beta}\|_{L^{2}(B_{1})},
\end{split}
\end{equation}
where we have  used that $\|\eta^{\beta}\|_{L^{\frac{2\hat{N}}{\hat{N}-2}}(B_{1})}=|B_{1}|^{\frac{\hat{N}-2}{2\hat{N}}-\frac{1}{2}}\eta^{\beta}|B_{1}|^{\frac{1}{2}}=|B_{1}|^{-\frac{1}{\hat{N}}}\|\eta^{\beta}\|_{L^{2}(B_{1})}\leq |B_{1}|^{-\frac{1}{\hat{N}}}\|\widetilde{w}^{\beta}\|_{L^{2}(B_{1})}$. 
Combining \eqref{eq a104rk054jtj540jt093} with \eqref{eq mf430jf0340kjf02k0k}, we obtain the estimate
\begin{equation*}
\|\widetilde{w}^{\beta}\|_{L^{\frac{2\hat{N}}{\hat{N}-2}}(B_{1})} \leq C_{8}\max\Bigl\{1, \sqrt{|\widetilde{\lambda}|}\Bigr\}\beta\|\widetilde{w}^{\beta}\|_{L^{2}(B_{1})},
\end{equation*}
where $C_{8}=C_{8}(L, N, \hat{N}, T, \gamma,  \mu, \max\{R^{\gamma}, 1\}, [f]_{C^{0,\gamma}}, \|D \widetilde{u}\|_{L^{\infty}(B_{1})})>0$.  Setting $C_{9}=C_{8}\max\Bigl\{1, \sqrt{|\widetilde{\lambda}|}\Bigr\}$ and $\zeta=\frac{\hat{N}}{\hat{N}-2}$,  we observe that the last inequality is equivalent to the following 
\begin{equation}\label{eq 09485uwongjusyhrlvnjdhuyts}
\|\widetilde{w}\|_{L^{2\beta \zeta}(B_{1})} \leq C_{9}^{\frac{1}{\beta}}\beta^{\frac{1}{\beta}}\|\widetilde{w}\|_{L^{2\beta}(B_{1})}. 
\end{equation}
Choosing $\beta=\zeta^{m}$, $m\in \mathbb{N}$, in view of \eqref{eq 09485uwongjusyhrlvnjdhuyts}, we obtain
\begin{align*}
 \|\widetilde{w}\|_{L^{2\zeta^{m+1}}(B_{1})} & \leq {\prod_{i=0}^{m}} (C_{9}\zeta^{i})^{\zeta^{-i}} \|\widetilde{w}\|_{L^{2}(B_{1})} \\ 
&=C_{9}^{\frac{\zeta}{\zeta-1}}\zeta^{\frac{\zeta}{(\zeta-1)^{2}}} \|\widetilde{w}\|_{L^{2}(B_{1})}.
\end{align*}
Letting $m$ tend to $+\infty$ and then using the triangle inequality, Poincaré's inequality, the triangle inequality again, and \eqref{eq estonL2normofDv}, we deduce the following chain of estimates
\begin{equation*}\begin{split}
\|(\widetilde{v}-\widetilde{u})_{+}\|_{L^{\infty}(B_{1})} &\leq \zeta^{\frac{\zeta}{(\zeta-1)^{2}}} \Bigl(C_{8} \max\Bigl\{1, \sqrt{|\widetilde{\lambda}|}\Bigr\}\Bigr)^{\frac{\hat{N}}{2}}(\|\widetilde{v}-\widetilde{u}\|_{L^{2}(B_{1})}+\eta |B_{1}|^{\frac{1}{2}})\\
& \leq C_{10}\max\Bigl\{1, \sqrt{|\widetilde{\lambda}|}\Bigr\}^{\frac{\hat{N}}{2}}(\|D\widetilde{v}\|_{L^{2}(B_{1})} +(\|D\widetilde{u}\|_{L^{\infty}(B_{1})} +\eta) |B_{1}|^{\frac{1}{2}}) \\
& \leq C_{11}\max\left\{1, \sqrt{|\lambda|}\right\}^{\frac{\hat{N}}{2}},
\end{split}
\end{equation*}
where $C_{11}=C_{11}(C_{0}, L, N, \hat{N}, T, \gamma,  \mu, \max\{R^{\gamma}, 1\}, [f]_{C^{0,\gamma}}, \|D \widetilde{u}\|_{L^{\infty}(B_{1})})>0$. Repeating the same procedure with $(\widetilde{v}-\widetilde{u})_{-}$ instead of $(\widetilde{v}-\widetilde{u})_{+}$ in the definition of $\widetilde{w}$, we deduce that 
\[
\|\widetilde{v}-\widetilde{u}\|_{L^{\infty}(B_{1})} \leq C_{12}\max\Bigl\{1, \sqrt{|\widetilde{\lambda}|}\Bigr\}^{\frac{\hat{N}}{2}},
\]
which implies \eqref{eq linftyboundCRonabsofvminusu} and completes our proof of Lemma~\ref{lemma boundedness}.
\end{proof}

\noindent \textbf{Declaration.} The authors declare that this manuscript is entirely the result of their own work, and that all aspects of its conception, preparation, writing, and revision were carried out by the authors. At the final stage of the project, AI tools were used to assist in identifying some references in the existing literature. All mathematical arguments and results were independently developed and verified by the authors.

\bibliography{bib1}

@book {PDE,
    AUTHOR = {Gilbarg, D. and Trudinger, N. S.},
     TITLE = {Elliptic Partial Differential Equations of Second Order},
    SERIES = {Grundlehren der mathematischen Wissenschaften},
    VOLUME = {224},
 PUBLISHER = {Springer-Verlag, Berlin, second edition},
      YEAR = {2001},
}

@article{Figalli_2017,
author = {Figalli, A.},
title = {{Regularity of $\textrm{codimension-}1$ minimizing currents under minimal assumptions on the integrand}},
volume = {106},
journal = {J. Differential Geom.},
number = {3},
publisher = {Lehigh University},
pages = {371 - 391},
year = {2017},
doi = {10.4310/jdg/1500084021},
URL = {https://doi.org/10.4310/jdg/1500084021}
}

@article{DePhilMag,
title = {Dimensional estimates for singular sets in geometric variational problems with free boundaries},
author = {De Philippis, G. and Maggi, F.},
pages = {217-234},
volume = {2017},
number = {725},
journal = {J. Reine Angew. Math.},
year = {2017},
lastchecked = {2026-10-19}
}

@book{GM2012,
  author    = {Giaquinta, M. and Martinazzi, L.},
  title     = {An Introduction to the {R}egularity {T}heory for {E}lliptic {S}ystems, {H}armonic {M}aps and {M}inimal {G}raphs},
  edition   = {2nd},
  publisher = {Edizioni della Normale},
  address   = {Pisa},
  year      = {2012},
}

@article{ASNSP_1965,
     author = {Spanne, S.},
     title = {Some function spaces defined using the mean oscillation over cubes},
     journal = {Ann. Scuola Norm. Sup. Pisa Cl. Sci.},
     pages = {593-608},
     year = {1965},
     volume = {Ser. III (19)},
     number = {4},
}

@article{Log16,
     author = { Logaritsch, P.},
     title = {An obstacle problem for mean curvature flow},
     journal = {PhD thesis, {U}niversity of {L}eipzig},
     year = {2016},
}

@article {Taylor76,
    AUTHOR = {Taylor, J. E.},
     TITLE = {The structure of singularities in solutions to ellipsoidal
              variational problems with constraints in {${\mathbb {R}}\sp{3}$}},
   JOURNAL = {Ann. of Math. (2)},
  FJOURNAL = {Annals of Mathematics. Second Series},
    VOLUME = {103},
      YEAR = {1976},
    NUMBER = {3},
     PAGES = {541--546},
      ISSN = {0003-486X},
   MRCLASS = {49F22 (58A99)},
MRREVIEWER = {Klaus\ Steffen},
       DOI = {10.2307/1970950},
       URL = {https://doi.org/10.2307/1970950},
}

@article {Simmons,
    AUTHOR = {Simmons, D. A.},
     TITLE = {Regularity of almost-minimizers of {H}\"older-coefficient
              surface energies},
   JOURNAL = {Discrete Contin. Dyn. Syst.},
  FJOURNAL = {Discrete and Continuous Dynamical Systems},
    VOLUME = {42},
      YEAR = {2022},
    NUMBER = {7},
     PAGES = {3233--3299},
      ISSN = {1078-0947,1553-5231},
   MRCLASS = {49Q10 (49J45 49N60 49Q20 53A05)},
MRREVIEWER = {Juha\ K.\ Kinnunen},
       DOI = {10.3934/dcds.2022015},
       URL = {https://doi.org/10.3934/dcds.2022015},
}

@article {campanatoAMPA,
    AUTHOR = {Campanato, S.},
     TITLE = {Equazioni ellittiche del {${\rm II}^\circ $}ordine e spazi
              {${\germ L}\sp{(2,\lambda )}$}},
   JOURNAL = {Ann. Mat. Pura Appl. (4)},
  FJOURNAL = {Annali di Matematica Pura ed Applicata. Serie Quarta},
    VOLUME = {69},
      YEAR = {1965},
     PAGES = {321--381},
      ISSN = {0003-4622},
   MRCLASS = {35.42},
MRREVIEWER = {E.\ Magenes},
       DOI = {10.1007/BF02414377},
       URL = {https://doi-org.ezproxy.unibo.it/10.1007/BF02414377},
}

@book {giaquinta-book,
    AUTHOR = {Giaquinta, M.},
     TITLE = {Multiple integrals in the calculus of variations and nonlinear
              elliptic systems},
    SERIES = {Annals of Mathematics Studies},
    VOLUME = {105},
 PUBLISHER = {Princeton University Press, Princeton, NJ},
      YEAR = {1983},
     PAGES = {vii+297},
      ISBN = {0-691-08330-4; 0-691-08331-2},
   MRCLASS = {49-02 (35J60 58Exx)},
  MRREVIEWER = {U.\ D'Ambrosio},
}

@article {CFV14,
    AUTHOR = {Cozzi, M. and Farina, A. and Valdinoci, E.},
     TITLE = {Gradient bounds and rigidity results for singular, degenerate,
              anisotropic partial differential equations},
   JOURNAL = {Comm. Math. Phys.},
  FJOURNAL = {Communications in Mathematical Physics},
    VOLUME = {331},
      YEAR = {2014},
    NUMBER = {1},
     PAGES = {189--214},
      ISSN = {0010-3616,1432-0916},
   MRCLASS = {35J62 (35B07 35B53 35J20 35J61 35J92 35J93)},
MRREVIEWER = {Teemu\ Lukkari},
       DOI = {10.1007/s00220-014-2107-9},
       URL = {https://doi.org/10.1007/s00220-014-2107-9},
}

@article {CFV16,
    AUTHOR = {Cozzi, M. and Farina, A. and Valdinoci, E.},
     TITLE = {Monotonicity formulae and classification results for singular,
              degenerate, anisotropic {PDE}s},
   JOURNAL = {Adv. Math.},
  FJOURNAL = {Advances in Mathematics},
    VOLUME = {293},
      YEAR = {2016},
     PAGES = {343--381},
      ISSN = {0001-8708,1090-2082},
   MRCLASS = {35J92 (35B05 35J20 35J93)},
MRREVIEWER = {Vicen\c tiu\ D.\ R\u adulescu},
       DOI = {10.1016/j.aim.2016.02.014},
       URL = {https://doi.org/10.1016/j.aim.2016.02.014},
}

@article{Campanato,
     author = {Campanato, S.},
     title = {Proprietà di {H}\"olderianità di alcune classi di funzioni},
     journal = {Ann. Scuola Norm. Sup. Pisa Cl. Sci.},
     pages = {175-188},
     year = {1963},
     volume = {Ser. III (17)},
}

@article{GG1,
author={Giaquinta, M. and Giusti, E.},
title={Global {$C^{1,\alpha}$}-regularity for second order quasilinear elliptic equations in divergence form},
journal={J. Reine Angew. Math.},
volume={351},
pages={55-65},
year={1984},
}

@article{BCS_2023,
	author = {Beck, L. and Cinti, E. and Seis, C.},
	journal = {Calc. Var. Partial Differential Equations},
	number = {8},
	pages = {Paper No. 214, 20 pp.},
	title = {Optimal regularity of isoperimetric sets with {H}{\"o}lder densities},
	volume = {62},
	year = {2023},
	}

@article{DavidSemmes,
author={David, G. and Semmes, S.},
title={Quasiminimal surfaces of codimension 1 and {J}ohn domains},
journal={Pacific J. Math.},
volume={183},
number={2},
pages={213-277},
year={1998},
}

@article{Tamanini_1982,
author={Tamanini, I.},
title={Boundaries of {C}accioppoli sets with {H}\"older-continuous normal vector},
journal={J. Reine Angew. Math.},
volume={334},
number={2},
pages={27-39},
year={1982},
}

@article{Bombieri,
	author = {Bombieri, E.},
	journal = {Arch. Ration. Mech. Anal.},
	number = {2},
	pages = {99--130},
	title = {Regularity theory for almost minimal currents},
	volume = {78},
	year = {1982},
	}

@article{DPhMaggi,
	author = {De Philippis, G. and Maggi, F.},
	journal = {Arch. Ration. Mech. Anal.},
	number = {2},
	pages = {473--568},
	title = {Regularity of free boundaries in anisotropic capillarity problems and the validity of {Y}oung's law},
	volume = {216},
	year = {2015},
	}

@article{SSA,
author = {Schoen, R. and Simon, L. and Almgren, F. J.},
title = {{Regularity and singularity estimates on hypersurfaces minimizing parametric elliptic variational integrals}},
volume = {139},
journal = {Acta Math.},
pages = {217 -- 265},
year = {1977},
}

@article{KKLS,
author={Kinnunen, J. and Korte, R. and Lorent, A. and Shanmugalingam, N.},
title={Regularity of sets with quasiminimal boundary surfaces in metric spaces.},
journal={J. Geom. Anal.},
volume={23},
number={4},
pages={1607-1640},
year={2013},
}

@article{GG_1984,
author={Giaquinta, M. and Giusti, E.},
title={Quasiminima},
journal={Ann. Inst. H. Poincaré Anal. Non Linéaire},
volume={1},
number={2},
pages={79-107},
year={1984},
}

@article{CP_2017,
	author = {Cinti, E. and Pratelli, A.},
	journal = {Math. Ann.},
	number = {1},
	pages = {419-432},
	title = {Regularity of isoperimetric sets in $\mathbb{R}^{2}$ with density},
	volume = {368},
	year = {2017},
}

@article{CintiPratelli_2017,
title = {The $\varepsilon-\varepsilon^{\beta}$ property, the boundedness of isoperimetric sets in $\mathbb{R}^{N}$ with density, and some applications},
author = {Cinti, E. and Pratelli, A.},
pages = {65-103},
volume = {2017},
number = {728},
journal = {J. Reine Angew. Math.},
year = {2017},
}

@article{PratelliSaracco_2020,
title = {The $\varepsilon-\varepsilon^{\beta}$ property in the isoperimetric problem with double density, and the regularity of isoperimetric sets},
author = {Pratelli, A. and Saracco, G.},
pages = {539-555},
volume = {20},
number = {3},
journal = {Adv. Nonlinear Stud.},
year = {2020},
}
\bibliographystyle{plain}

\end{document}